\documentclass[a4paper,11pt,reqno]{amsart}

\usepackage[normalem]{ulem}
\usepackage{color}
\usepackage{amsmath}
\usepackage{amssymb}
\usepackage{array}
\usepackage{booktabs}
\usepackage{amsthm}
\usepackage[hidelinks]{hyperref}

\usepackage{enumitem}
\usepackage{tikz}

\theoremstyle{plain}
\newtheorem{thm}{Theorem}[section]
\newtheorem{prop}[thm]{Proposition}
\newtheorem{cor}[thm]{Corollary}
\newtheorem{lem}[thm]{Lemma}

\theoremstyle{definition}
\newtheorem{defn}[thm]{Definition}
\newtheorem{conj}{Conjecture}

\theoremstyle{remark}
\newtheorem{rem}[thm]{Remark}

\usepackage{setspace}
\newcommand{\m}{\mathfrak{m}}

\newcommand{\mb}{\mathfrak{b}}

\newcommand{\supp}{\mathrm{supp}}

\newcommand{\scal}{\mathrm{scal}}

\newcommand{\Ric}{\mathrm{Ric}}
\newcommand{\tr}{\mathrm{tr}}

\renewcommand{\div}{\operatorname{div}}

\usepackage{xspace}
\newcommand{\pmt}{\textbf{(PMT)}\xspace}

\usepackage{microtype}
\newcounter{mnotecount}[section]

\numberwithin{equation}{section}

\newtheorem{introthm}{\bf Theorem}

\title[Volume Comparison and Renormalised Volume]{Scalar Curvature, Volume Comparison and Renormalised Volume}

\author[S. McCormick]{Stephen McCormick}
\address{Division of Mathematical Sciences \\
	Lule{\aa} University of Technology \\
	971 87 Lule\aa \\
	Sweden} 
\email{stephen.mccormick@ltu.se}

\begin{document}
	
	\begin{abstract}		
        Schoen's volume comparison conjecture states that a hyperbolic metric on a closed manifold minimises volume among all metrics with scalar curvature bounded below by that of the hyperbolic metric. It holds in dimension $2$ by Gauss--Bonnet and in dimension $3$ by Perelman's resolution of the Geometrisation Conjecture, but remains open in higher dimensions. We formulate a version for compact manifolds with boundary, comparing dual volume with that of the hyperbolic domain with the same boundary metric, and we prove this in dimension $3$, with rigidity. In fact, we show that the dual volume difference is bounded below by a topological invariant. The proof makes use of the renormalised volume of asymptotically hyperbolic manifolds (or rather, more generally, the volume-renormalised mass) which we express as the limit of differences of volumes of closed manifolds. In dimension $3$, this proves positivity of the renormalised volume (and volume-renormalised mass) with rigidity, in full generality under the natural scalar curvature lower bound. More precisely, we show the renormalised volume is bounded below by a multiple of the simplicial volume of the one-point compactification of the manifold. By also proving a positive mass theorem with corners and a large sphere limit for a quasi-local version of the mass, we show that, under suitable assumptions, the boundary version of this volume comparison conjecture and the positivity of the volume-renormalised mass are equivalent in every dimension.
 	\end{abstract}
	
	\maketitle


\section{Introduction}
Schoen's volume comparison conjecture \cite{Schoen1989} states that given a closed hyperbolic $n$-manifold $(\Omega,\mathring g)$, any other metric $g$ on $\Omega$ with scalar curvature satisfying $\scal_g\geq\scal_{\mathring g}$ has volume
\begin{equation*}
	\mathrm{Vol}_g(\Omega)\geq\mathrm{Vol}_{\mathring g}(\Omega),
\end{equation*}
with equality if and only if $g$ is hyperbolic, which in dimension $n\geq3$ implies $g$ is isometric to $\mathring g$. In dimension $2$ this immediately follows from the Gauss--Bonnet theorem, and in dimension $3$ it is a consequence of Perelman's resolution of the Geometrisation Conjecture \cite{Perelman2002,Perelman2003} (see also \cite{AgolStormThurston2007}). In higher dimensions, there are some partial results such as the work of Besson, Courtois and Gallot, who proved the conjecture for metrics close to $\mathring g$ \cite{BCG1991} (see also \cite{Yuan2021}) and proved the inequality under a stronger Ricci curvature bound \cite{BCG1995}. However, the general statement remains open in dimensions $n\geq4$. In this article we study versions of the conjecture for compact manifolds with boundary and for asymptotically hyperbolic manifolds, and in particular, the relationship between both of these conjectures.

For a compact manifold with boundary, it's clear that a boundary condition is required for any such volume comparison result to be possible. However, Miao and Tam observed that fixing the boundary metric is not strong enough for this volume comparison conjecture to hold in the case of manifolds with boundary \cite{MiaoTam2009}. That is, on a small geodesic ball in hyperbolic space, it is possible to find a metric $g$ with the same scalar curvature, smaller volume, and the same induced metric on the boundary. On the other hand, fixing both the boundary metric and mean curvature is too strong. This can be seen by noting that if the boundary metric and mean curvature agree with the boundary of a domain in $\mathbb H^n$, then one can construct a manifold with corners in the sense of Miao \cite{Miao2002} by gluing $(\Omega,g)$ to the exterior of that domain in $\mathbb H^n$ along the boundary. This gives an asymptotically hyperbolic manifold with corners and scalar curvature bounded below by that of $\mathbb H^n$, having vanishing mass. The expected rigidity of the asymptotically hyperbolic positive mass theorem with corners then would imply $(\Omega,g)$ must be isometric to a domain in $\mathbb H^n$. In fact, in dimension $3$ it follows directly from Theorem~3.8 of \cite{ShiTam2007} without requiring the full rigidity statement.

With this in mind, instead of fixing additional data on the boundary, we compare a combination of the volume and the total mean curvature of the boundary. Our first main result is the following volume comparison theorem in dimension $3$. Below and throughout we write $(\mathbb H^n_\kappa, \mb_\kappa)$ to denote hyperbolic space with sectional curvatures $-\kappa^2$. 
\begin{introthm}[Corollary \ref{cor-dim3}]\label{thm-intromain}
	Let $(\Omega,g)$ be a compact $3$-manifold with spherical boundary with scalar curvature $\scal_g\geq-6\kappa^2$, and assume that the boundary has positive mean curvature and Gauss curvature $K_{\partial \Omega}>-\kappa^2$, for some $\kappa>0$. Then
	\begin{equation}\label{eq-main}
		\mathrm{Vol}_g(\Omega)-\frac1{2\kappa^2}\int_{\partial \Omega}H\,dA\geq \mathrm{Vol}_{\mb_\kappa}(\Omega_o)-\frac1{2\kappa^2}\int_{\partial \Omega_o}H_o\,dA+\frac{V_3}{\kappa^3}\|\widehat\Omega\|,
	\end{equation}
	where $\Omega_o$ is the region in $\mathbb H^3_\kappa$ bounded by the unique (up to hyperbolic isometry) isometric embedding of $\partial \Omega$ into $\mathbb H^3_\kappa$ \cite{Pogorelov1964}, $H_o$ is the mean curvature of $\partial \Omega_o$ in $\mathbb H^3_\kappa$, $\|\widehat\Omega\|$ is the simplicial volume\footnote{For non-orientable $\widehat\Omega$, we take the simplicial volume to be half that of its orientation double cover, as usual.} of the closed manifold $\widehat\Omega$ obtained by gluing a ball to $\Omega$ along $\partial\Omega$, and $V_3$ is the volume of the regular ideal tetrahedron in $\mathbb H^3$. Furthermore, equality holds in \eqref{eq-main} if and only if $(\Omega,g)$ is isometric to $(\Omega_o,\mb_\kappa)$.
\end{introthm}
For example, if $\Omega$ is diffeomorphic to a closed $3$-manifold $Q$ with a ball removed, and $g_Q$ is a hyperbolic metric on $Q$ with sectional curvatures $-\kappa^2$, then the last term in \eqref{eq-main} is $\mathrm{Vol}_{g_Q}(Q)$ \cite{Gromov1982}.

\begin{rem}
    The first two terms on the right-hand side of \eqref{eq-main} are the dual volume of $\Omega_o$ in the sense of Mazzoli \cite{mazzoli2021dual}, and the left-hand side is the same quantity computed for $(\Omega,g)$.
\end{rem}

Theorem \ref{thm-intromain} follows from a lower bound for the non-compact version of the conjecture, which involves the notion of renormalised volume in place of the volume. Throughout this article, we consider volume comparison through the lens of positive mass theorems by considering the more general volume-renormalised mass. The volume-renormalised mass $\m_{VR}$ introduced by Dahl, Kr\"oncke and the author \cite{DahlKroenckeMcCormick2025} extends the notion of renormalised volume to a weaker decay setting and understands it as a mass-like invariant (see Section \ref{sec-setup}). Our second main result is the following lower bound on this mass, which we prove in dimension $3$.
\begin{introthm}[Theorem \ref{thm-dim3PMT}]\label{thm-introdim3}
	Let $(M,g)$ be an asymptotically hyperbolic $3$-manifold of order $\tau>1$ with $\scal_g\geq-6$ and $\scal_g+6\in L^1(M)$. Then
    \begin{equation*}
        \m_{VR}(M,g)\geq4V_3\|\widehat M\|,
    \end{equation*}
    where $\widehat M$ is the one-point compactification of $M$, and $V_3$ and $\|\cdot\|$ are as in Theorem \ref{thm-intromain}. If $\tau>2$, this says that the renormalised volume of $(M,g)$ is at least $V_3\|\widehat M\|$. In particular, $\m_{VR}(M,g)\geq0$, and equality holds if and only if $(M,g)$ is isometric to $(\mathbb H^3,\mb)$.
\end{introthm}
Previously positivity of $\m_{VR}$ (or even the regular renormalised volume) was only known for orientable $3$-manifolds $M$ whose second homology group $H_2(M;\mathbb Z)$ contains no spherical classes \cite{KronckeOronzioPinoy2025} (see also \cite{BrendleChodosh2014,DahlKroenckeMcCormick2025}). We briefly also remark that from the perspective of physics, this can be understood as a lower bound on holographic complexity in the AdS/CFT correspondence (see \cite{EngelhardtFolkestad2022} and the references therein).

The proof of Theorem \ref{thm-introdim3} is motivated by an argument of Reiris that proves positivity of the ADM mass of asymptotically flat $3$-manifolds \cite{Reiris2009}. We replace large balls in closed hyperbolic manifolds $(Y,g_Y)$ by large regions of $M$ to obtain closed manifolds $(N_R,\widetilde g_R)$. Then the key to the argument is that the volume-renormalised mass is recovered exactly as a limit of differences of volumes of closed manifolds, which holds in all dimensions (Theorem \ref{thm-glue}). Since $\scal_{\widetilde g_R}\geq-6$ and $N_R$ is the connected sum $Y\#\widehat M$, in dimension $3$ its volume is bounded below by $\mathrm{Vol}_{g_Y}(Y)+V_3\|\widehat M\|$ \cite{Perelman2002,Perelman2003}.

To pass from the asymptotically hyperbolic setting to compact manifolds with boundary, we use the quantity
\begin{equation}\label{eq-qlmintro}
	\m_V(\Omega,g)=2\int_{\partial \Omega}(H_o-H)\,dA+2\kappa^2(n-1)\left(\mathrm{Vol}_g(\Omega)-\mathrm{Vol}_{\mb_\kappa}(\Omega_o)\right),
\end{equation}
which we call the volume mass. For $n=3$ and $\kappa=1$, \eqref{eq-main} can be written as $\m_V(\Omega,g)\geq4V_3\|\widehat\Omega\|$, so Theorem \ref{thm-intromain} can be viewed as a positive mass theorem for a quasi-local volume-renormalised mass, and this idea is at the heart of this article. We remark that this Brown--York-type quasi-localisation of the volume-renormalised mass also appears in the Hamiltonian reduction that leads to understanding the volume-renormalised mass as a reduced Hamiltonian \cite{dahl2025volume}. Here we follow the approach of Shi and Tam \cite{ShiTam2002} who proved positivity of the Brown--York quasi-local mass, and first construct an asymptotically hyperbolic extension of $(\Omega,g)$ with constant scalar curvature via a quasi-spherical construction \`a la Bartnik \cite{Bartnik1993}. In particular, we make use of the asymptotically hyperbolic analogue of this construction developed by Wang and Yau \cite{WangYau2007}, Shi and Tam \cite{ShiTam2007}, and Kwong \cite{Kwong2013}. We then prove that the volume mass is monotone along a foliation and converges to the volume-renormalised mass at infinity.

The extension meets $(\Omega,g)$ along a corner in the sense of Miao \cite{Miao2002}, so we also must prove that the positivity of the volume-renormalised mass is unaffected by the inclusion of a corner. To this end, we prove the positive mass theorem for manifolds with corners for the volume-renormalised mass in all dimensions where the smooth positive mass theorem holds, which may be of independent interest. A precise definition of a manifold with corners is given in Section \ref{sec-setup}, but the positive volume-renormalised mass theorem with corners is roughly stated as follows.
\begin{introthm}[Theorem \ref{thm-cornersPMT}]\label{thm-introcorners}
	Let $(M,g_-,g_+)$ be a manifold with corners obtained by gluing a compact manifold $(M_-,g_-)$ and an asymptotically hyperbolic manifold $(M_+,g_+)$ along their common boundary. Assume that the positive mass theorem for the volume-renormalised mass holds for smooth metrics on $M$. If $\scal_{g_\pm}\geq-n(n-1)$ and the mean curvatures $H_\pm$ of $\partial M_\pm$, both with respect to the normal pointing into $M_+$, satisfy $H_-\geq H_+$, then $\m_{VR}(M,g_-,g_+)\geq0$.
\end{introthm}

We remark that the restriction to dimension $3$ is used in the proof of Theorem \ref{thm-intromain} in three distinct places. These are the existence of the isometric embedding of $\partial\Omega$ into $\mathbb H^3_\kappa$, the positivity of the volume-renormalised mass (Theorem \ref{thm-introdim3}), and the fact that Einstein metrics in dimension $3$ have constant curvature. Everything else holds in all dimensions, which leads us to propose the following version of the volume comparison conjecture for manifolds with boundary. Below and throughout the article, we will always assume $n\geq3$ unless otherwise stated and restrict to $n=3$ where required.
\begin{conj}\label{conj1}
    Let $(\Omega,g)$ be a compact $n$-manifold with connected boundary $\partial \Omega$ and scalar curvature bounded below by $-n(n-1)\kappa^2$. Assume further that $\partial \Omega$ is strictly mean convex, has sectional curvatures greater than $-\kappa^2$ and admits an isometric embedding into $\mathbb H^n_\kappa$ whose image bounds a domain $\Omega_o$ and has mean curvature $H_o$. Then
    	\begin{equation}\label{eq-conj}
		\mathrm{Vol}_g(\Omega)-\frac1{\kappa^2(n-1)}\int_{\partial \Omega}H\,dA\geq \mathrm{Vol}_{\mb_\kappa}(\Omega_o)-\frac1{\kappa^2(n-1)}\int_{\partial \Omega_o}H_o\,dA,
	\end{equation}
    where $\mb_\kappa$ is the standard hyperbolic metric on $\mathbb H^n_\kappa$, with equality if and only if $(\Omega,g)$ is isometric to $(\Omega_o,\mb_\kappa)$.
\end{conj}
\begin{rem}
    Multiplying \eqref{eq-conj} by $\kappa^2$ and formally letting $\kappa\to0$ gives $\int_{\partial\Omega}H\,dA\leq\int_{\partial\Omega_o}H_o\,dA$ with $\Omega_o\subset\mathbb R^n$, which is the positivity of the Brown--York quasi-local mass due to Shi and Tam \cite{ShiTam2002}. The hypotheses for the conjecture are based on their proof and the subsequent asymptotically hyperbolic analogue due to Shi and Tam \cite{ShiTam2007}, Wang and Yau \cite{WangYau2007} and Kwong \cite{Kwong2013} in higher dimensions.
\end{rem}
\begin{rem}
	Just as Schoen's volume comparison conjecture (without boundary) follows from Gauss--Bonnet in dimension $2$, the inequality \eqref{eq-conj} also follows from Gauss--Bonnet in dimension $2$ for surfaces with boundary. Let $(\Omega,g)$ be a compact surface with connected boundary and $\scal_g=2K\geq-2\kappa^2$, and let $H$ be the geodesic curvature of $\partial\Omega$. For any domain $\Omega_o\subset\mathbb H^2_\kappa$ bounded by a simple closed curve with geodesic curvature $H_o$, the Gauss--Bonnet theorem applied to both $\Omega$ and $\Omega_o$ gives
	\begin{equation*}
	\begin{split}
		\kappa^2\mathrm{Vol}_g(\Omega)-\int_{\partial\Omega}H\,ds&\geq-\int_\Omega K\,dA-\int_{\partial\Omega}H\,ds=-2\pi\chi(\Omega)\\
		&\geq-2\pi=\kappa^2\mathrm{Vol}_{\mb_\kappa}(\Omega_o)-\int_{\partial\Omega_o}H_o\,ds.
	\end{split}
	\end{equation*}
	Note that this uses neither an isometric embedding of $\partial\Omega$ nor the convexity assumptions, and equality holds if and only if $\Omega$ is a disc and $K\equiv-\kappa^2$.
\end{rem}
Theorem \ref{thm-intromain} establishes Conjecture \ref{conj1} in dimension $3$, and the same argument gives the inequality \eqref{eq-conj} whenever the positive mass theorem for the volume-renormalised mass holds and the boundary admits a strictly convex isometric embedding. That is, we prove the following.
\begin{introthm}[Theorem \ref{thm-alldim}]\label{thm-intro2}
	Let $(\Omega,g)$ be a compact $n$-manifold with connected boundary. Assume that the positive mass theorem for the volume-renormalised mass holds in dimension $n$ and that the scalar curvature satisfies $\scal_g\geq-n(n-1)\kappa^2$ for some $\kappa>0$, and the boundary has positive mean curvature and admits a strictly convex isometric embedding into $\mathbb H_\kappa^n$.

	Then
	\begin{equation}\label{eq-main2}
		\mathrm{Vol}_g(\Omega)-\frac1{\kappa^2(n-1)}\int_{\partial \Omega}H\,dA\geq \mathrm{Vol}_{\mb_\kappa}(\Omega_o)-\frac1{\kappa^2(n-1)}\int_{\partial \Omega_o}H_o\,dA,
	\end{equation}
	where $\Omega_o$ is a region in $\mathbb H^n_\kappa$ bounded by the isometric embedding of $\partial \Omega$ into $\mathbb H^n_\kappa$, and $H_o$ is its mean curvature in $\mathbb H^n_\kappa$.
\end{introthm}

In addition to proving that the positive mass theorem for the volume-renormalised mass implies our main volume comparison theorem, we also prove a kind of converse statement. That is, we prove that if Conjecture \ref{conj1} is established in higher dimensions then it necessarily implies the positivity of the volume-renormalised mass, under a few additional assumptions. In particular, this requires a roundness condition on coordinate spheres near infinity which can be ensured with a stronger definition of asymptotically hyperbolic, and further assuming certain large spheres near infinity can be isometrically embedded in hyperbolic space. That is to say, the volume comparison conjecture is in some sense equivalent to a positive mass theorem for the volume-renormalised mass.

To show this, we prove that the large sphere limit of $\m_V$ recovers the volume-renormalised mass. This also justifies calling $\m_V$ a quasi-local volume-renormalised mass. Again, we state a rough version of the result here and the precise statement can be found in Section \ref{sec-largesphere}.
\begin{introthm}[Theorem \ref{thm-largesphere}]\label{intro-largesphere}
	Let $(M,g)$ be asymptotically hyperbolic of order $\tau>\frac{n-1}{2}$ with $\scal_g+n(n-1)\in L^1(M)$, and let $\Omega_R$ be the regions bounded by the coordinate spheres $S_R$ near infinity. Assuming an asymptotic roundness condition on $S_R$ and the existence of certain isometric embeddings $X_R$ of $S_R$ into $\mathbb H^n$, then we have
	\begin{equation*}
		\lim_{R\to\infty}\m_V(\Omega_R,g;X_R)=\m_{VR}(M,g).
	\end{equation*}
\end{introthm}
We remark that the isometric embeddings required are guaranteed to exist when $n=3$, and the roundness near infinity holds, for example, when $g$ admits a smooth conformal compactification and $\tau$ is an integer (see Section \ref{sec-largesphere}). This includes the class of asymptotically hyperbolic metrics considered by Wang \cite{Wang2001}. Furthermore, we expect this condition can be dropped and the result to hold for general asymptotically hyperbolic manifolds.

\begin{rem}
    Theorem \ref{thm-intromain} can be viewed as a bound on the total mean curvature of fill-ins of $\partial\Omega$ with $\scal_g\geq-6\kappa^2$ and $H>0$, in the spirit of Gromov \cite{Gromov2018},
    \begin{equation*}
        \int_{\partial\Omega}H\,dA\leq\int_{\partial\Omega_o}H_o\,dA+2\kappa^2\left(\mathrm{Vol}_g(\Omega)-\mathrm{Vol}_{\mb_\kappa}(\Omega_o)\right).
    \end{equation*}
    Gromov conjectured that the total mean curvature of such fill-ins is bounded by a constant depending only on the boundary metric and the scalar curvature lower bound \cite{Gromov2019} (see also Conjecture~1.1 of \cite{ShiWangWei2022} and \cite{MantoulidisMiao2017,ShiWangWeiZhu2021,Miao2021}). Recently, B\"ar proved a bound of this form for spin fill-ins with $H\geq0$ \cite{Baer2026}, which in dimension $3$ can be expressed as
    \begin{equation*}
        \int_{\partial\Omega}H\,dA\leq C(\partial\Omega,\gamma)+2\kappa|\partial\Omega|,
    \end{equation*}
    where $C(\partial\Omega,\gamma)$ is a constant depending only on the induced metric $\gamma$ on $\partial\Omega$, and $|\partial\Omega|$ is the area of $\partial\Omega$. Since B\"ar's bound does not involve the volume of $\Omega$, for fill-ins with large volume it is a stronger mean curvature bound than what Theorem \ref{thm-intromain} gives. On the other hand, Theorem \ref{thm-intromain} is sharp and characterises the equality case.
\end{rem}

We begin by describing the basic setup in Section \ref{sec-setup}, as well as giving some standard definitions. Section \ref{sec-exts} then constructs asymptotically hyperbolic extensions of a given compact manifold with boundary, following the ideas of Shi and Tam \cite{ShiTam2002} and subsequent work in the asymptotically hyperbolic setting \cite{Kwong2013,ShiTam2007,WangYau2007}, and proves the monotonicity of $\m_V$ along them. In Section \ref{sec-dim3}, we prove the lower bound on the volume-renormalised mass in dimension $3$, and in Section \ref{sec-corners} we extend it to manifolds with corners. Then in Section \ref{sec-volcomp} we bring everything together to prove Theorems \ref{thm-intromain} and \ref{thm-intro2}. Section \ref{sec-largesphere} then proves the large sphere limit for $\m_V$, which is not required for the other results but may be of independent interest.

\addtocontents{toc}{\protect\setcounter{tocdepth}{0}}
\section*{Acknowledgements}
The author is supported by the Olle Engkvist Foundation (239-0644), the Magnus Bergvall Foundation, and foundations managed by the Royal Swedish Academy of Sciences.

\section*{AI Disclosure} What a strange time to be alive...\\

The core mathematical idea of the work presented here was developed without AI tools, over the past 18 months or so. However, I began using Anthropic's Claude at some point during the writing phase, which led to many improvements of the work. This was predominantly through interactions with Claude (Opus 5.5 and later Fable 5.2) while writing the paper in VS Code with the Claude Code extension. The use includes editing the writing, checking mathematical arguments and was especially useful in searching the literature to find new connections that I was previously unaware of. Most notably was the discovery of the proof of the positive mass theorem given by Reiris \cite{Reiris2009}, and using those ideas to establish the main result in Section \ref{sec-dim3} through further interactions with Claude.

\addtocontents{toc}{\protect\setcounter{tocdepth}{2}}

\section{Setup and definitions}\label{sec-setup}

Throughout the article, all manifolds are assumed connected, the dimension is $n\geq3$, and manifolds and metrics are smooth unless otherwise stated. For $\kappa>0$, we denote by $\mathbb H^n_\kappa$ hyperbolic space with sectional curvatures equal to $-\kappa^2$, and write $\mb_\kappa$ for the associated hyperbolic metric. All of our main results can be obtained from the case $\kappa=1$ by rescaling, so we generally assume $\kappa=1$ with this understanding in mind, and simply write $\mathbb H^n=\mathbb H^n_1$ and $\mb=\mb_1$. We work with the convention that $\Delta_g=\tr_g\nabla^2$.

To set some conventions, we write the hyperbolic metric in coordinates as $\mb=dr^2+\sinh^2(r)\sigma$, where $\sigma$ is the round metric on $\mathbb S^{n-1}$. Throughout, we denote by $B_R=\{r<R\}$ the open ball of radius $R>0$ and by $E_R=\mathbb H^n\setminus\overline{B_R}$ its exterior region in $\mathbb H^n$. For decay and regularity, we make use of weighted H\"older spaces $C^{k,\alpha}_\delta=e^{-\delta r}C^{k,\alpha}$, equipped with the norm $\|u\|_{k,\alpha,\delta}=\|e^{\delta r}u\|_{C^{k,\alpha}}$, where weighted spaces of sections of bundles are defined in the usual way (see, for example, \cite{Lee2006}).
\begin{defn}
    We say a Riemannian manifold $(M,g)$ is asymptotically hyperbolic of order $\tau>0$ if it is conformally compact of class $C^{2,\alpha}$ with sectional curvatures tending to $-1$ at infinity, and there exists a compact set $K\subset M$, a constant $R_0>0$, and a diffeomorphism $\Phi:M\setminus K\to E_{R_0}$ such that $\Phi_*g-\mb\in C^{2,\alpha}_\tau$.
\end{defn}
We fix $\Phi$ and use it to identify $M\setminus K$ with $E_{R_0}$. For $R>R_0$, let $S_R$ denote the sphere $\{r=R\}$, and let $\Omega_R\subset M$ be the region bounded by $S_R$ in $M$. The renormalised volume of $(M,g)$ is
\begin{equation}\label{eq-RV}
    \lim_{R\to\infty}\left(\mathrm{Vol}_g(\Omega_R)-\mathrm{Vol}_{\mb}(B_R)\right),
\end{equation}
when this limit exists.
\begin{defn}[\cite{DahlKroenckeMcCormick2025}]
    The volume-renormalised mass of an asymptotically hyperbolic manifold $(M,g)$ is
    \begin{equation}\begin{split}\label{eq-mVR}
        \m_{VR}(M,g)=\lim_{R\to\infty}\bigg(&\int_{S_R}\left(\div_{\mb}g-d\tr_{\mb}g\right)(\nu)\,dA_{\mb}\\
        &+2(n-1)\left(\mathrm{Vol}_g(\Omega_R)-\mathrm{Vol}_{\mb}(B_R)\right)\bigg),
    \end{split}\end{equation}
    where $\nu$ is the outward unit normal to $S_R$ with respect to $\mb$.
\end{defn}
It was proven by Dahl, Kr\"oncke and the author \cite{DahlKroenckeMcCormick2025} that this limit exists and is finite if $\tau>\frac{n-1}{2}$ and $\scal_g+n(n-1)\in L^1(M)$. Furthermore, under some additional regularity assumptions up to the conformal boundary, it is proven that $\m_{VR}$ is independent of the chart $\Phi$. Note that if $\tau>n-1$, then the boundary term in \eqref{eq-mVR} vanishes in the limit and $\m_{VR}(M,g)$ is simply $2(n-1)$ times the renormalised volume \eqref{eq-RV}. In Section \ref{sec-dim3}, we prove in dimension $3$ that $\m_{VR}$ is always non-negative when $\scal_g+6\geq0$ and vanishes only when $(M,g)$ is isometric to $(\mathbb H^3,\mb)$.

Now let $(\Omega,g)$ be a compact Riemannian manifold with connected boundary $\Sigma=\partial\Omega$, and let $\gamma$ be the induced metric on $\Sigma$. Assume there exists an isometric embedding $X:\Sigma\to\mathbb H^n$, and let $\Omega_o\subset\mathbb H^n$ be the domain bounded by $X(\Sigma)$. We denote by $H$ the mean curvature of $\Sigma$ in $\Omega$, while $H_o$ denotes the mean curvature of $X(\Sigma)$ in $\mathbb H^n$, both with respect to the outward pointing unit normal. We define the following Brown--York type quasi-localisation of the volume-renormalised mass, which we will call the \textit{volume mass}, of $(\Omega,g)$ with respect to $X$ as
\begin{equation}\label{eq-qlmX}
    \m_V(\Omega,g;X)=2\int_{\Sigma}(H_o-H)\,dA-2(n-1)\left(\mathrm{Vol}_{\mb}(\Omega_o)-\mathrm{Vol}_g(\Omega)\right),
\end{equation}
where $dA$ is the area element of $\gamma$.

In Section \ref{sec-corners}, we will prove that the positive mass theorem for the volume-renormalised mass extends naturally to manifolds with corners. We recall here the definition of a manifold with corners.
\begin{defn}\label{defn-corners}
    Let $M_-$ be a compact manifold with boundary $\Sigma$ and let $M_+$ be another manifold with compact boundary diffeomorphic to $\Sigma$. Consider Riemannian metrics $g_\pm$ on $M_\pm$, smooth up to the boundary, that induce the same metric on $\Sigma$, after identifying $\Sigma$ with both boundaries. We call $(M,g_-,g_+)$, where $M=M_-\cup_\Sigma M_+$ is obtained by identifying the boundaries, a manifold with corners along $\Sigma$. We denote by $H_\pm$ the mean curvature of $\Sigma$ in $(M_\pm,g_\pm)$ with respect to the unit normal pointing into $M_+$.
    
    If $(M_+,g_+)$ is asymptotically hyperbolic, we define the volume-renormalised mass $\m_{VR}(M,g_-,g_+)$ by \eqref{eq-mVR}, where the volume of $\Omega_R$ is computed using $g_-$ on $M_-$ and $g_+$ on $M_+$.
\end{defn}

\section{Quasi-spherical extensions and monotonicity}\label{sec-exts}
Motivated by the quasi-spherical construction of Bartnik \cite{Bartnik1993}, Shi and Tam set up and solved a parabolic prescribed scalar curvature equation on the exterior of a convex domain in $\mathbb R^3$ \cite{ShiTam2002}. This was used to extend a compact manifold $(\Omega,g)$ with boundary, out to an asymptotically flat manifold, while preserving non-negative scalar curvature (in the distributional sense across the boundary of $\Omega$). They further proved monotonicity of the Brown--York mass along a natural foliation of this asymptotically flat extension and then positivity of the Brown--York mass follows directly from the positive mass theorem (with corners). An analogue of this construction was developed in the asymptotically hyperbolic setting by Wang and Yau in the analysis of their own quasi-local mass definition \cite{WangYau2007} (see also \cite{ShiTam2007}), and Kwong \cite{Kwong2013} extended this to higher dimensions. Since $\m_V$ is a Brown--York type quasi-local version of the volume-renormalised mass \cite{DahlKroenckeMcCormick2025,dahl2025volume}, we follow similar ideas to prove its positivity.

Let $(\Omega,g)$ be a compact $n$-dimensional manifold with connected boundary $\Sigma=\partial \Omega$ having positive (outward) mean curvature $H>0$. Furthermore we will assume there exists an isometric embedding of $\Sigma$ into $\mathbb H^n$ as a strictly convex hypersurface, and fix such an embedding $X$. Let $\Sigma_o=X(\Sigma)$ be its image and $\Omega_o$ be the domain bounded by $\Sigma_o$ in $\mathbb H^n$. Strict convexity allows us to write the hyperbolic metric $\mb$ on $\mathbb H^n\setminus\Omega_o=\Sigma_o\times[0,\infty)$ as
\begin{equation}
	\mb=ds^2+\gamma_s,
\end{equation}
noting $\gamma_0$ is (isometric to) the induced metric on $\Sigma$.

The idea of the construction is to then introduce a warping factor and consider the exterior metric
\begin{equation}\label{eq-warpedexteriormetric}
	g_u=u^2ds^2+\gamma_s,
\end{equation} 
for a smooth function $u>0$ on $\mathbb H^n\setminus\Omega_o$. Then, slightly abusing notation to write $H_o$ and $A_o$ for the mean curvature and second fundamental form of each surface $\Sigma_s$ of constant $s$ in $\mathbb H^n$, as a function on $\mathbb H^n\setminus\Omega_o$, the scalar curvature of $g_u$ is given by (see \cite{ShiTam2007,WangYau2007})
\begin{equation}
	\scal_{g_u}=\scal_{\gamma_s}-\frac{|A_o|^2+H_o^2+2\frac{\partial H_o}{\partial s}}{u^2}+\frac{2H_o\frac{\partial u}{\partial s}}{u^3}-\frac{2}{u}\Delta_{\gamma_s}u.
\end{equation} 
From this, it follows that prescribing $\scal_{g_u}=-n(n-1)$ is equivalent to solving for $u$,
\begin{equation}\label{eq-PDE}
	H_o \frac{\partial u}{\partial s}=u^2\Delta_{\gamma_s}u+\frac12\left(\scal_{\gamma_s}+n(n-1)\right)\left(u-u^3\right).
\end{equation}
Note that by \cite{WangYau2007} (see also Lemma~1.1 of \cite{Kwong2013}), strict convexity of $\Sigma_o$ suffices to ensure that each $\Sigma_s$ is also strictly convex, so $H_o$ is a strictly positive function on $\mathbb H^n\setminus\Omega_o$. The mean curvature $H_u$ of $\Sigma_o$ with respect to $g_u$ is given by $H_u=u^{-1}H_o$, so in order to prescribe the boundary mean curvature equal to some function $H>0$, we must impose the initial condition
\begin{equation}\label{eq-boundcond}
	u(\cdot,0)=\frac{H_o}{H}.
\end{equation}

Wang and Yau proved that the system \eqref{eq-PDE}--\eqref{eq-boundcond} has a unique smooth positive solution \cite{WangYau2007} in the case $n=3$, and subsequently Kwong showed that the argument extends to all dimensions $n\geq3$ \cite{Kwong2013}. In particular, the metric $g_u$ given by \eqref{eq-warpedexteriormetric} is smooth with scalar curvature equal to $-n(n-1)$, and is asymptotically hyperbolic of order $\tau=n$.

The idea is to let $H$ be the mean curvature of the boundary of a given compact manifold $(\Omega,g)$, so that the boundary of $(M_+=\Sigma\times[0,\infty),g_u)$ has matching mean curvature, and then the manifold with corners $(\Omega\cup_\Sigma M_+,g,g_u)$, obtained by identifying the boundaries of $\Omega$ and $M_+$, has scalar curvature bounded below by $-n(n-1)$ in the distributional sense along the corner. We will later show that the positive volume-renormalised mass theorem extends to such manifolds with corners (Theorem \ref{thm-cornersPMT}).

Given such an exterior metric $g_u$ as constructed above, we define
\begin{equation}
    \mathcal V(s) = \mathrm{Vol}_g(\Omega)-\mathrm{Vol}_{\mb}(\Omega_o)+ \int_0^s\,\int_{\Sigma_t}(u-1)dA_t\,dt.
\end{equation}

\begin{lem}\label{lem-renvollim}
    The limit of $\mathcal V(s)$ as $s$ tends to infinity is finite and recovers the renormalised volume of $(\Omega\cup_\Sigma M_+,g,g_u)$.
\end{lem}
\begin{proof}
By Lemma~1.1 of \cite{Kwong2013} (see also Section~2 of \cite{WangYau2007}), $e^{-2s}\gamma_s$ is uniformly equivalent to the round metric on $\mathbb S^{n-1}$ and $|u-1|\leq Ce^{-ns}$. In particular, the area of each leaf is controlled by $|\Sigma_s|_{\gamma_s}\leq Ce^{(n-1)s}$ and therefore we have
\begin{equation}\label{eq-ucontrol}
    \int_{\Sigma_s}|u-1|\,dA_s\leq Ce^{-s},
\end{equation}
where we use $C$ for a constant that may vary from line to line. In particular, it follows that $u-1\in L^1$, and
\begin{equation*}
    \mathcal V_\infty=\lim_{s\to \infty}\mathcal V(s)=\mathrm{Vol}_g(\Omega)-\mathrm{Vol}_{\mb}(\Omega_o)+\int_{\mathbb H^n\setminus\Omega_o}(u-1)\,dV_{\mb}.
\end{equation*}
For sufficiently large $R$ to ensure that $\Omega_o\subset B_R$, the region $\Omega_R$ bounded by $S_R$ is given by $\Omega\cup(B_R\setminus\Omega_o)$, and computing its volume using $g$ on $\Omega$ and $g_u$ on $M_+$ gives
\begin{equation*}\begin{split}
    \mathrm{Vol}(\Omega_R)-\mathrm{Vol}_{\mb}(B_R)&=\mathrm{Vol}_g(\Omega)+\mathrm{Vol}_{g_u}(B_R\setminus\Omega_o)-\mathrm{Vol}_{\mb}(B_R)\\
    &=\mathrm{Vol}_g(\Omega)-\mathrm{Vol}_{\mb}(\Omega_o)+\int_{B_R\setminus\Omega_o}(u-1)\,dV_{\mb},
\end{split}\end{equation*}
since $dV_{g_u}=u\,dV_{\mb}$. Furthermore, since $u-1\in L^1$, this also converges to $\mathcal V_\infty$, which is therefore equal to the renormalised volume.
\end{proof}
We now consider
\begin{equation}
    v(s)=\frac{1}{(n-1)}\int_{\Sigma_s}(H_o-H_u)\,dA_s+\mathcal V(s),
\end{equation}
recalling that $H_u=u^{-1}H_o$. Note that $v(s)$ is proportional to the volume mass $\m_V$ of the manifold with corners obtained by gluing the constructed exterior region to $\Omega$. That is
\begin{equation*}
    2(n-1)v(s)=\m_V(\Omega\cup_\Sigma(\Sigma\times[0,s]),g,g_u)
\end{equation*}
where we have omitted reference to the implied isometric embedding $X$, for the sake of presentation. Since $H_o$ and $u^{-1}$ are bounded, we can make use of \eqref{eq-ucontrol} again to see
\begin{align*}
    \left|\int_{\Sigma_s}(H_o-H_u)\,dA_s\right|&=\left|\int_{\Sigma_s}H_ou^{-1}(u-1)\,dA_s\right|\\
    &\leq Ce^{-ns}|\Sigma_s|_{\gamma_s}\\
    &\leq Ce^{-s}.
\end{align*}
Therefore the surface integral in $v(s)$ vanishes in the limit and $v(s)$ also converges to the renormalised volume of $(\Omega\cup_\Sigma M_+,g,g_u)$ as $s\to\infty$.

Since
\begin{equation}
    v(0)=\frac{1}{2(n-1)}\m_V(\Omega,g),
\end{equation}
non-negativity of $v(0)$ is equivalent to
\begin{equation}
    \mathrm{Vol}_g(\Omega)-\frac{1}{n-1}\int_{\Sigma}H\,dA\geq\mathrm{Vol}_{\mb}(\Omega_o)-\frac{1}{n-1}\int_{\Sigma_o}H_o\,dA,    
\end{equation}
which is what we aim to prove.

We now consider the surface term in $v(s)$ separately,
\begin{equation}
    I(s)=\int_{\Sigma_s}H_o(1-u^{-1})\,dA_s,
\end{equation}
which is essentially the quantity considered by Shi and Tam \cite{ShiTam2002} originally in their proof.

Recall the evolution of the reference mean curvature is simply (cf. \cite{WangYau2007})
\begin{equation}
    \frac{\partial H_o}{\partial s}=(n-1)-|A_o|^2,
\end{equation}
where $A_o$ denotes the second fundamental form of $\Sigma_s$ in $\mathbb H^n$.

From this we readily calculate
\begin{align*}
    I'(s)&=\int_{\Sigma_s}\left( ((n-1)-|A_o|^2)(1-u^{-1})+H_ou^{-2}\frac{\partial u}{\partial s}+H_o^2(1-u^{-1}) \right)\,dA_s\\
    &=\int_{\Sigma_s}\left( (\scal_{\gamma_s}+(n-1)^2)(1-u^{-1})+H_ou^{-2}\frac{\partial u}{\partial s}\right)\,dA_s,
\end{align*}
where we have made use of the Gauss equation. Inserting the evolution equation for $u$, \eqref{eq-PDE} gives
\begin{align*}
        I'(s)=\int_{\Sigma_s}\,&\,\Big( (\scal_{\gamma_s}+(n-1)^2)(1-u^{-1})\\
        &+\frac12( \scal_{\gamma_s}+n(n-1))(u^{-1}-u)\Big)\,dA_s
\end{align*}
where the Laplacian term has been integrated to zero. Since
\begin{equation}
    \mathcal V'(s)=\int_{\Sigma_s}(u-1)dA_s
\end{equation}
we have
\begin{align*}
    2(n-1)v'(s)&=\int_{\Sigma_s}\big( 2(\scal_{\gamma_s}+(n-1)^2)(1-u^{-1})\\
    &\quad+( \scal_{\gamma_s}+n(n-1))(u^{-1}-u)+2(n-1)(u-1)\big)\,dA_s.
\end{align*}
After some algebraic simplifications we arrive at
\begin{align*}
    2(n-1)v'(s)&=-\int_{\Sigma_s}(\scal_{\gamma_s}+(n-1)(n-2))\frac{(u-1)^2}{u}\,dA_s.
\end{align*}
The Gauss equation and the fact that each $\Sigma_s$ is strictly convex gives
\begin{equation}
    \scal_{\gamma_s}+(n-1)(n-2)=H_o^2-|A_o|^2>0,
\end{equation}
so $v$ is non-increasing and constant if and only if $u\equiv1$. Bringing everything together, we arrive at the following proposition.
\begin{prop}\label{prop-QLVRineq}
	Let $(\Omega,g)$ be a compact $n$-dimensional manifold with connected boundary $\Sigma$ having mean curvature $H>0$, and assume there exists an isometric embedding $X$ of $\Sigma$ into $\mathbb H^n$ as a strictly convex hypersurface with mean curvature $H_o$. Then the manifold with corners $(\Omega\cup_\Sigma M_+,g,g_u)$ constructed above is asymptotically hyperbolic of order $n$, satisfies $\scal_{g_u}=-n(n-1)$ on $M_+$, and the mean curvatures of $\Sigma$ with respect to $g$ and $g_u$ agree. Furthermore,
	\begin{equation}\label{eq-QLVRineq}
	\begin{split}
		\m_V(\Omega,g;X)&-\m_{VR}(\Omega\cup_\Sigma M_+,g,g_u)\\
		&=\int_0^\infty\int_{\Sigma_s}\left(H_o^2-|A_o|^2\right)\frac{(u-1)^2}{u}\,dA_s\,ds\geq0,
	\end{split}
	\end{equation}
	with equality if and only if $H=H_o$.
\end{prop}

\section{Positivity of renormalised volume in dimension $3$}\label{sec-dim3}
Dahl, Kr\"oncke and the author proved the positive mass theorem for the volume-renormalised mass in some special cases including for metrics on $\mathbb R^3$ \cite{DahlKroenckeMcCormick2025}, which follows from the positivity of the renormalised volume due to Brendle and Chodosh \cite{BrendleChodosh2014} (see also Section 5 of \cite{Chodosh2016}). Then Kr\"oncke, Oronzio and Pinoy extended this to any orientable $3$-manifold $M$ such that the second homology group $H_2(M;\mathbb Z)$ contains no spherical classes \cite{KronckeOronzioPinoy2025}. In this section, we remove both topological assumptions and prove a lower bound for the volume-renormalised mass of every asymptotically hyperbolic $3$-manifold in terms of the simplicial volume of its one-point compactification, which in particular gives positivity. Furthermore, we show that equality characterises hyperbolic space.

Throughout this section, let $(M,g)$ be an asymptotically hyperbolic manifold of order $\tau>\frac{n-1}{2}$ with $\scal_g\geq-n(n-1)$ and $\scal_g+n(n-1)\in L^1(M)$. As in Section \ref{sec-setup}, we identify $M\setminus K$ with $E_{R_0}$, denote by $\Omega_R$ the region of $M$ bounded by the coordinate sphere $S_R$ for $R>R_0$, and write $e=g-\mb$, so that $|e|_{\mb}+|\nabla^{\mb}e|_{\mb}+|(\nabla^{\mb})^2e|_{\mb}\leq Ce^{-\tau r}$, where $C$ denotes a constant that may change from line to line.

The argument is adapted from a proof of the classical asymptotically flat positive mass theorem in dimension $3$ due to Reiris \cite{Reiris2009}. The idea is to replace a large geodesic ball in some closed hyperbolic manifold by the region of an asymptotically hyperbolic manifold bounded by a large coordinate sphere, and then use a conformal change to correct for any scalar curvature that drops below $-n(n-1)$. We show that the difference between the volume of the resulting closed manifold and that of the hyperbolic manifold tends to $\frac{1}{2(n-1)}$ times the volume-renormalised mass as the coordinate sphere grows. In dimension $3$, the lower bound then follows from (a generalisation of) Schoen's volume comparison conjecture, which holds there due to the work of Perelman \cite{Perelman2002,Perelman2003} (see \cite{Anderson2006}).

\subsection{Reduction to volume comparison for closed manifolds}
We will work with $R>R_0+1$ so that a sphere of radius $R-1$ is still in the asymptotic end, and we aim to replace a ball of radius $R$ in a closed hyperbolic manifold with $\Omega_R$. To this end, we first need a closed hyperbolic $n$-manifold $(Y,g_Y)$ containing an open subset isometric to $B_{R+1}\subset\mathbb H^n$, with which we can then identify $B_{R+1}$. It is known that such manifolds exist for every $R$. For example, in Theorem 4.1 of \cite{FejesTothKuperbergKuperberg1998}, closed hyperbolic manifolds with arbitrarily large injectivity radius are constructed. Such a manifold contains a ball of radius $R+1$ around each point, and by passing to a double cover if necessary, we may assume that $Y$ is orientable.

Let $N_R$ be the closed manifold obtained by replacing $B_R\subset Y$ with $\Omega_R$, gluing along $S_R=\partial B_R$ (see Figure \ref{fig-gluing} below).
\begin{figure}[ht]
\centering
\begin{tikzpicture}[scale=0.78,
    lab/.style={font=\small, anchor=west},
    lead/.style={gray!70!black, thin}]
  \draw[thick, fill=gray!10]
    plot[smooth cycle, tension=0.75] coordinates
    {(-3.9,0.4) (-3.4,2.7) (-1.0,3.5) (1.7,3.3) (3.6,2.3) (4.0,-0.4) (3.3,-3.0) (0.8,-4.1) (-2.1,-4.0) (-3.8,-2.4)};
  \fill[blue!14] (0,0) circle (2.5);
  \fill[orange!28] (0,0) circle (1.85);
  \fill[orange!10] (0,0) circle (1.2);
  \draw[dashed] (0,0) circle (1.2);
  \draw[very thick] (0,0) circle (1.85);
  \draw[dashed] (0,0) circle (2.5);
  \node[font=\small] at (0,0) {$(\Omega_{R-1},g)$};
  \draw[lead] (20:1.52) -- (5.0,1.8);
  \node[lab] at (5.0,1.8) {$\Omega_R\setminus\Omega_{R-1}$};
  \draw[lead] (-10:2.18) -- (5.0,0.4);
  \node[lab] at (5.0,0.4) {$B_{R+1}\setminus B_R$};
  \draw[lead] (165:1.85) -- (-5.0,1.1);
  \node[lab, anchor=east] at (-5.0,1.1) {$S_R$};
  \node[font=\small] at (-1.0,-3.25) {$(Y\setminus B_{R+1},g_Y)$};
\end{tikzpicture}
\caption{The closed manifold $N_R$ near the gluing sphere $S_R$.}\label{fig-gluing}
\end{figure}
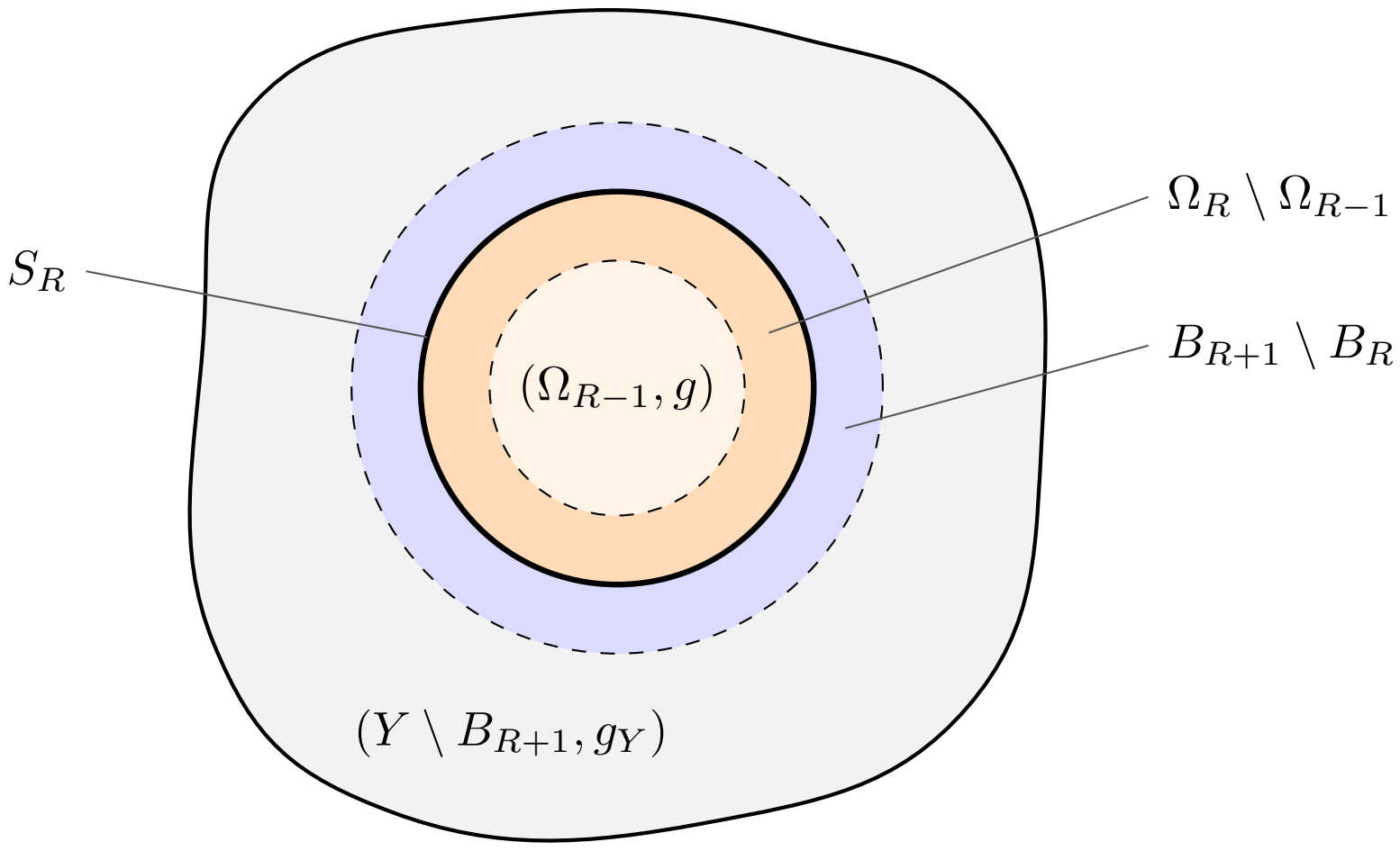

We fix a smooth function $\eta:[0,1]\to[0,1]$ with $\eta=1$ on $[0,\frac14]$ and $\eta=0$ on $[\frac34,1]$, and define a smooth metric on $N_R$ by
\begin{equation*}
    g_R=\begin{cases}g&\text{on }\Omega_R,\\ \mb+\eta(r-R)\,e&\text{on }B_{R+1}\setminus B_R,\\ g_Y&\text{on }Y\setminus B_{R+1},\end{cases}
\end{equation*}
interpolating between $g$ and $g_Y$. In the annular region $B_{R+1}\setminus B_R$, the scalar curvature of $g_R$ may be less than $-n(n-1)$, but only by a small amount for large $R$, which we now estimate. Recall that the linearisation of the scalar curvature at $\mb$ is given by
\begin{equation}\label{eq-linscal}
\begin{split}
    D_{\mb}\scal[h]&=\div_{\mb}\div_{\mb}h-\Delta_{\mb}\tr_{\mb}h-\langle\Ric_{\mb},h\rangle\\
    &=\div_{\mb}\left(\div_{\mb}h-d\tr_{\mb}h\right)+(n-1)\tr_{\mb}h.
\end{split}
\end{equation}
Let $h_R=\eta(r-R)e$ on $B_{R+1}\setminus B_R$, so that we can simply write $g_R=\mb+h_R$ there, then Taylor expanding the scalar curvature gives
\begin{equation}\label{eq-scalexp}
    \scal_{g_R}+n(n-1)=D_{\mb}\scal[h_R]+O\left(|h_R|^2+|\nabla h_R|^2+|h_R||\nabla^2h_R|\right),
\end{equation}
where for notational simplicity, the norms with no metric indicated should be understood as being with respect to $\mb$. Note that we have $|h_R|+|\nabla h_R|+|\nabla^2h_R|\leq Ce^{-\tau R}$, so \eqref{eq-scalexp} gives $|\scal_{g_R}+n(n-1)|\leq Ce^{-\tau R}$ on $B_{R+1}\setminus B_R$. By the same argument, replacing $h_R$ with $e$, we also have $|\scal_g+n(n-1)|\leq Ce^{-\tau R}$ on $\Omega_R\setminus\Omega_{R-1}$. We next use a conformal transformation to correct for any scalar curvature below $-n(n-1)$. To this end, let $\zeta_R$ be a smooth cut-off function on $N_R$ satisfying $0\leq\zeta_R\leq1$, equal to $1$ on $\Omega_{R-1}$ and to $0$ outside $\Omega_{R-1/2}$, and let
\begin{equation*}
    \psi_R=(1-\zeta_R)\left(\scal_{g_R}+n(n-1)\right).
\end{equation*}
Since $\scal_{g_Y}=-n(n-1)$, the function $\psi_R$ is supported in the annular region $(\Omega_R\setminus\Omega_{R-1})\cup(\overline{B_{R+1}}\setminus B_R)$. The following lemma gives us the conformal transformation we need to correct the scalar curvature in this region.
\begin{lem}\label{lem-closedconformal}
    Let $(N,\bar g)$ be a closed manifold and $\psi$ be a smooth function on $N$ satisfying $\max|\psi|\leq\frac12n(n-1)$. Then there exists a smooth positive function $w$ on $N$ satisfying $|w-1|\leq C\max|\psi|$, such that $\widetilde g=w^{4/(n-2)}\bar g$ satisfies
    \begin{equation}\label{eq-closedscal}
        \scal_{\widetilde g}+n(n-1)=w^{-\frac{4}{n-2}}\left(\scal_{\bar g}+n(n-1)-\psi\right)
    \end{equation}
    and
    \begin{equation}\label{eq-closedvol}
        \left|2(n-1)\left(\mathrm{Vol}_{\widetilde g}(N)-\mathrm{Vol}_{\bar g}(N)\right)+\int_N\psi\,dV_{\bar g}\right|\leq C(\max|\psi|)^2\,\mathrm{Vol}_{\bar g}(\supp\psi),
    \end{equation}
    where $C$ depends only on the dimension $n$.
\end{lem}
\begin{proof}
First note that \eqref{eq-closedscal} is equivalent to
\begin{equation}\label{eq-closedPDE}
    \frac{4(n-1)}{n-2}\Delta_{\bar g}w=\psi w+n(n-1)\left(w^{\frac{n+2}{n-2}}-w\right),
\end{equation}
by the standard formula for scalar curvature under a conformal change. One can quickly check that the constants $w_\pm=\left(1\pm\frac{\max|\psi|}{n(n-1)}\right)^{(n-2)/4}$ give sub- and supersolutions to \eqref{eq-closedPDE}. Therefore \eqref{eq-closedPDE} admits a smooth solution $w$ satisfying $\left(\frac12\right)^{(n-2)/4}\leq w_-\leq w\leq w_+\leq\left(\frac32\right)^{(n-2)/4}$, and in particular $|w-1|\leq C\max|\psi|$.

Integrating \eqref{eq-closedPDE} against $w$ gives
\begin{equation*}
    n(n-1)\int_N\left(w^{\frac{2n}{n-2}}-w^2\right)dV_{\bar g}=-\frac{4(n-1)}{n-2}\int_N|\nabla w|^2\,dV_{\bar g}-\int_N\psi w^2\,dV_{\bar g},
\end{equation*}
which we can write as 
\begin{equation*}\begin{split}
    n(n-1)&\left(\mathrm{Vol}_{\widetilde g}(N)-\mathrm{Vol}_{\bar g}(N)+\int_N\left(1-w^2\right)dV_{\bar g}\right)\\
    &=-\frac{4(n-1)}{n-2}\int_N|\nabla w|^2\,dV_{\bar g}-\int_N\psi w^2\,dV_{\bar g},
\end{split}
\end{equation*}
where we used $dV_{\widetilde g}=w^{\frac{2n}{n-2}}dV_{\bar g}$. Now note that $-\frac{n-2}{n}\left(w^{\frac{2n}{n-2}}-1\right)=2(1-w)+O\left((w-1)^2\right)$, which to first order agrees with $1-w^2=2(1-w)-(w-1)^2$. Making use of this and adding $\int_N\psi\,dV_{\bar g}$ to both sides, we obtain
\begin{equation}\label{eq-closedvolid}
\begin{split}
    2(n-1)&\left(\mathrm{Vol}_{\widetilde g}(N)-\mathrm{Vol}_{\bar g}(N)\right)+\int_N\psi\,dV_{\bar g}\\
    &=-\frac{4(n-1)}{n-2}\int_N|\nabla w|^2\,dV_{\bar g}-\int_N\psi\left(w^2-1\right)dV_{\bar g}\\
    &\quad+\int_NO\left((w-1)^2\right)dV_{\bar g}.
\end{split}
\end{equation}
The left-hand side is the combination we want to bound in \eqref{eq-closedvol}. To bound the integrals of $(w-1)^2$ and $|\nabla w|^2$, we integrate \eqref{eq-closedPDE} against $(w-1)$ now instead, which gives
\begin{equation}\label{eq-wboundstep}
\begin{split}
    \frac{4(n-1)}{n-2}\int_N|\nabla w|^2\,dV_{\bar g}&+n(n-1)\int_N\left(w^{\frac{n+2}{n-2}}-w\right)(w-1)\,dV_{\bar g}\\
    &=-\int_N\psi w(w-1)\,dV_{\bar g}\leq C(\max|\psi|)^2\,\mathrm{Vol}_{\bar g}(\supp\psi),
\end{split}
\end{equation}
where we made use of $|w-1|\leq C\max|\psi|$. Now note that
\begin{equation*}
    \left(w^{\frac{n+2}{n-2}}-w\right)(w-1)=w\left(w^{\frac{4}{n-2}}-1\right)(w-1)\geq c(w-1)^2
\end{equation*}
since $w\geq w_->0$. That is, the second integrand on the left-hand side of \eqref{eq-wboundstep} is bounded below by $c(w-1)^2$, and therefore it follows that the integrals of $|\nabla w|^2$ and $(w-1)^2$ are bounded by $C(\max|\psi|)^2\,\mathrm{Vol}_{\bar g}(\supp\psi)$. Since $|\psi(w^2-1)|\leq C(\max|\psi|)^2$, the same bound holds for the remaining term of \eqref{eq-closedvolid}, and \eqref{eq-closedvol} follows.
\end{proof}
We now apply Lemma \ref{lem-closedconformal} to the function $\psi_R$ constructed above. By the bounds for the scalar curvature, we have
\begin{equation}\label{eq-psiR}
    \max|\psi_R|\leq Ce^{-\tau R},
\end{equation}
so $\max|\psi_R|\leq\frac12n(n-1)$ for $R$ sufficiently large, and therefore Lemma \ref{lem-closedconformal} applies. In particular, for each large $R$ we obtain a function $w_R$ with $|w_R-1|\leq Ce^{-\tau R}$, and a metric $\widetilde g_R=w_R^{4/(n-2)}g_R$ on $N_R$ satisfying $\scal_{\widetilde g_R}\geq-n(n-1)$, with equality outside $\Omega_{R-1/2}$. It remains to compare its volume with $\m_{VR}(M,g)$. For $R>R_0$ we let
\begin{equation}\label{eq-muR}
    \mu_R=\int_{S_R}\left(\div_{\mb}e-d\tr_{\mb}e\right)(\nu)\,dA_{\mb}+2(n-1)\left(\mathrm{Vol}_g(\Omega_R)-\mathrm{Vol}_{\mb}(B_R)\right),
\end{equation}
so that $\mu_R\to\m_{VR}(M,g)$ as $R\to\infty$ by \eqref{eq-mVR}.
\begin{thm}\label{thm-glue}
    For all sufficiently large $R$, the metric $\widetilde g_R$ on $N_R$ constructed above satisfies
    \begin{equation}\label{eq-glue}
    \begin{split}
        2(n-1)&\left(\mathrm{Vol}_{\widetilde g_R}(N_R)-\mathrm{Vol}_{g_Y}(Y)\right)\\
        &=\mu_R-\int_{\Omega_R\setminus\Omega_{R-1}}(1-\zeta_R)\left(\scal_g+n(n-1)\right)dV_g\\
        &\quad+O\left(e^{-(2\tau-n+1)R}\right).
    \end{split}
    \end{equation}
    In particular, $2(n-1)\left(\mathrm{Vol}_{\widetilde g_R}(N_R)-\mathrm{Vol}_{g_Y}(Y)\right)\to\m_{VR}(M,g)$ as $R\to\infty$.
\end{thm}
\begin{proof}
    The proof is similar in spirit to the proof that $\m_{VR}$ is well-defined and finite by Dahl, Kr\"oncke and the author (Theorem 3.1 of \cite{DahlKroenckeMcCormick2025}). We first write $\mathrm{Vol}_{\widetilde g_R}(N_R)-\mathrm{Vol}_{g_Y}(Y)$  as the combination
\begin{equation*}
\mathrm{Vol}_{\widetilde g_R}(N_R)-\mathrm{Vol}_{g_R}(N_R)+\mathrm{Vol}_{g_R}(N_R)-\mathrm{Vol}_{g_Y}(Y)    
\end{equation*}
and consider the first two terms and the last two terms separately. Since $\psi_R$ has support on an annular domain with volume bounded by $Ce^{(n-1)R}$, Lemma \ref{lem-closedconformal} and \eqref{eq-psiR} give
\begin{equation*}
    2(n-1)\left(\mathrm{Vol}_{\widetilde g_R}(N_R)-\mathrm{Vol}_{g_R}(N_R)\right)=-\int_{N_R}\psi_R\,dV_{g_R}+O\left(e^{-(2\tau-n+1)R}\right).
\end{equation*}
Recalling $\psi_R=(1-\zeta_R)\left(\scal_{g_R}+n(n-1)\right)$ where $\zeta_R=0$ outside $\Omega_R$, and $\scal_{g_Y}=-n(n-1)$, we see that
\begin{equation*}
\begin{split}
    \int_{N_R}\psi_R\,dV_{g_R}=&\int_{\Omega_R\setminus\Omega_{R-1}}(1-\zeta_R)\left(\scal_g+n(n-1)\right)dV_g\\
    &+\int_{B_{R+1}\setminus B_R}\left(\scal_{g_R}+n(n-1)\right)dV_{g_R}.
\end{split}
\end{equation*}
For the second volume difference, since $g_R=g_Y$ outside $B_{R+1}$, we have
\begin{equation*}
\begin{split}
    \mathrm{Vol}_{g_R}(N_R)-\mathrm{Vol}_{g_Y}(Y)=&\,\mathrm{Vol}_g(\Omega_R)-\mathrm{Vol}_{\mb}(B_R)\\
    &+\mathrm{Vol}_{g_R}(B_{R+1}\setminus B_R)-\mathrm{Vol}_{\mb}(B_{R+1}\setminus B_R).
\end{split}
\end{equation*}
Combining these, we obtain
\begin{equation*}
\begin{split}
    2(n-1)\big(\mathrm{Vol}_{\widetilde g_R}(N_R)&-\mathrm{Vol}_{g_Y}(Y)\big)\\
    =&-\int_{\Omega_R\setminus\Omega_{R-1}}(1-\zeta_R)\left(\scal_g+n(n-1)\right)dV_g\\
    &+2(n-1)\left(\mathrm{Vol}_g(\Omega_R)-\mathrm{Vol}_{\mb}(B_R)\right)\\
    &+2(n-1)\big(\mathrm{Vol}_{g_R}(B_{R+1}\setminus B_R)-\mathrm{Vol}_{\mb}(B_{R+1}\setminus B_R)\big)\\
    &-\int_{B_{R+1}\setminus B_R}\left(\scal_{g_R}+n(n-1)\right)dV_{g_R}\\
    &+O\left(e^{-(2\tau-n+1)R}\right).
\end{split}
\end{equation*}
Comparing this with equations \eqref{eq-muR} and \eqref{eq-glue}, we see that we must show that the two terms involving $B_{R+1}\setminus B_R$ combine to give
\begin{equation}\label{eq-scalbreakup}
    \int_{S_R}\left(\div_{\mb}e-d\tr_{\mb}e\right)(\nu)\,dA_{\mb}
    \end{equation}
up to $O\left(e^{-(2\tau-n+1)R}\right)$. Recall that on the annular region $B_{R+1}\setminus B_R$, we have $g_R=\mb+h_R$. Since $h_R=e$ near $S_R$ and $h_R=0$ near $\partial B_{R+1}$, we use the Taylor expansion of scalar curvature \eqref{eq-scalexp} again, to find
\begin{equation*}
\begin{split}
    \int_{B_{R+1}\setminus B_R}&\left(\scal_{g_R}+n(n-1)\right)dV_{g_R}\\
    &=-\int_{S_R}\left(\div_{\mb}e-d\tr_{\mb}e\right)(\nu)\,dA_{\mb}\\
    &\quad+(n-1)\int_{B_{R+1}\setminus B_R}\tr_{\mb}h_R\,dV_{\mb}+O\left(e^{-(2\tau-n+1)R}\right),
\end{split}
\end{equation*}
where we have used that the volume of $B_{R+1}\setminus B_R$ is $O\left(e^{(n-1)R}\right)$, and that since $|\scal_{g_R}+n(n-1)|\leq Ce^{-\tau R}$, we freely replace $dV_{\mb}$ with $dV_{g_R}$ and absorb the difference into the $O\left(e^{-(2\tau-n+1)R}\right)$ term. Similarly, the volume form has the expansion
\begin{equation*}
    dV_{\mb+h}=\left(1+\frac12\tr_{\mb}h+O(|h|^2)\right)dV_{\mb},
\end{equation*}
which gives
\begin{equation*}
\begin{split}
    \mathrm{Vol}_{g_R}(B_{R+1}\setminus B_R)&-\mathrm{Vol}_{\mb}(B_{R+1}\setminus B_R)\\
    &=\frac12\int_{B_{R+1}\setminus B_R}\tr_{\mb}h_R\,dV_{\mb}+O\left(e^{-(2\tau-n+1)R}\right).
\end{split}
\end{equation*}
It follows that the terms involving $\tr_{\mb}h_R$ cancel, and we obtain
\begin{equation*}
\begin{split}
    2(n-1)\big(\mathrm{Vol}_{g_R}(B_{R+1}\setminus B_R)&-\mathrm{Vol}_{\mb}(B_{R+1}\setminus B_R)\big)\\
    &-\int_{B_{R+1}\setminus B_R}\left(\scal_{g_R}+n(n-1)\right)dV_{g_R}\\
    &=\int_{S_R}\left(\div_{\mb}e-d\tr_{\mb}e\right)(\nu)\,dA_{\mb}\\
    &\quad+O\left(e^{-(2\tau-n+1)R}\right),
\end{split}
\end{equation*}
which proves \eqref{eq-glue}. Finally, note that the integral in \eqref{eq-glue} tends to zero as $R\to\infty$, since $\scal_g+n(n-1)\in L^1(M)$.
\end{proof}

\subsection{The lower bound in dimension $3$}
We are now able to prove the lower bound on $\m_{VR}$ in dimension $3$ by applying the volume comparison result for closed $3$-manifolds that follows from Perelman's work on the Geometrisation Conjecture \cite{Perelman2002,Perelman2003}.
\begin{thm}\label{thm-dim3PMT}
    Let $(M,g)$ be an asymptotically hyperbolic $3$-manifold of order $\tau>1$ with $\scal_g\geq-6$ and $\scal_g+6\in L^1(M)$, and let $\widehat M$ be the one-point compactification of $M$. Then
    \begin{equation}\label{eq-dim3bound}
        \m_{VR}(M,g)\geq4V_3\|\widehat M\|,
    \end{equation}
    where $\|\widehat M\|$ is the simplicial volume of $\widehat M$\footnote{If $\widehat M$ is not orientable, $\|\widehat M\|$ denotes half the simplicial volume of its orientation double cover.} and $V_3$ is the volume of the regular ideal tetrahedron in $\mathbb H^3$, with equality if and only if $(M,g)$ is isometric to $(\mathbb H^3,\mb)$. In particular, $\m_{VR}(M,g)\geq0$, with equality if and only if $(M,g)$ is isometric to $(\mathbb H^3,\mb)$.
\end{thm}
\begin{proof}
We first recall the following consequence of Perelman's proof of the Geometrisation Conjecture. If $N$ is a closed orientable $3$-manifold and $\bar g$ is a metric on $N$ with $\scal_{\bar g}\geq-6$, then $\mathrm{Vol}_{\bar g}(N)\geq V_3\|N\|$ (see Theorem 3.1 of \cite{AgolStormThurston2007}). Note that when $N$ is a closed hyperbolic manifold, $V_3\|N\|$ is exactly the volume of $N$ \cite{Gromov1982}, so this is precisely Schoen's volume comparison conjecture in dimension $3$. If the manifold $N_R$ constructed above were diffeomorphic to $Y$, this would directly give $\mathrm{Vol}_{\widetilde g_R}(N_R)\geq\mathrm{Vol}_{g_Y}(Y)$ and positivity of $\m_{VR}$ would follow from Theorem \ref{thm-glue}. However, in general, $N_R$ is in fact the connected sum $Y\#\widehat M$, since gluing a ball to $\Omega_R$ gives $\widehat M$. Suppose first that $M$ is orientable, so that $N_R$ is too. For $R$ sufficiently large, Theorem \ref{thm-glue} applies and $\scal_{\widetilde g_R}\geq-6$, and since the simplicial volume is additive under connected sums \cite{Gromov1982}, we still have
\begin{equation*}
    \mathrm{Vol}_{\widetilde g_R}(N_R)\geq V_3\|N_R\|=V_3\|Y\|+V_3\|\widehat M\|=\mathrm{Vol}_{g_Y}(Y)+V_3\|\widehat M\|.
\end{equation*}

If $M$ is not orientable, then as $Y\setminus B_R$ is orientable, the orientation double cover of $N_R$ is the connected sum of two copies of $Y$ and the orientation double cover of $\widehat M$, and the same argument gives $2\mathrm{Vol}_{\widetilde g_R}(N_R)\geq2\mathrm{Vol}_{g_Y}(Y)+2V_3\|\widehat M\|$. In either case, since the integral in \eqref{eq-glue} is non-negative, we obtain
\begin{equation}\label{eq-dim3vol}
    4V_3\|\widehat M\|\leq4\left(\mathrm{Vol}_{\widetilde g_R}(N_R)-\mathrm{Vol}_{g_Y}(Y)\right)\leq\mu_R+Ce^{-2(\tau-1)R},
\end{equation}
and letting $R\to\infty$ gives \eqref{eq-dim3bound}.

We now turn to rigidity, and suppose that equality holds in \eqref{eq-dim3bound}. Let $h$ be a smooth symmetric $2$-tensor with compact support in $M$. On $\Omega_{R-1}$ we have $\psi_R=0$ and $g_R=g$, so there $w_R$ solves $8\Delta_gw_R=6(w_R^5-w_R)$, and $|w_R-1|\leq Ce^{-\tau R}$. Standard elliptic estimates therefore give $\widetilde g_R\to g$ in $C^2_{\mathrm{loc}}(M)$ as $R\to\infty$. This means that for sufficiently large $R$ and small $|t|$, $\bar g_{R,t}=\widetilde g_R+th$ defines a metric on $N_R$. Furthermore, $\psi_{R,t}=\scal_{\bar g_{R,t}}-\scal_{\widetilde g_R}$ is supported in the support of $h$ and satisfies $\max|\psi_{R,t}|\leq C|t|$. In particular, taking $|t|$ sufficiently small ensures $\max|\psi_{R,t}|\leq 3$, so Lemma \ref{lem-closedconformal} can be applied.

Let $\widetilde g_{R,t}$ be the metric given by Lemma \ref{lem-closedconformal} with $\bar g=\bar g_{R,t}$ and $\psi=\psi_{R,t}$. By \eqref{eq-closedscal}, $\scal_{\widetilde g_{R,t}}+6$ is a positive multiple of $\scal_{\widetilde g_R}+6\geq0$, so as above, $\mathrm{Vol}_{\widetilde g_{R,t}}(N_R)\geq\mathrm{Vol}_{g_Y}(Y)+V_3\|\widehat M\|$. Recall that $\psi_{R,t}=\scal_{\widetilde g_R+th}-\scal_{\widetilde g_R}$, so Taylor expanding in $t$, we obtain $\psi_{R,t}=t\,D_{\widetilde g_R}\scal[h]+O(t^2)$, where $D_{\widetilde g_R}\scal$ is the linearised scalar curvature (cf.\ \eqref{eq-linscal}). Integrating the linearised scalar curvature over the closed manifold $N_R$ and noting that $dV_{\bar g_{R,t}}$ differs from $dV_{\widetilde g_R}$ by $O(t)$, we find
\begin{equation*}
    \int_{N_R}\psi_{R,t}\,dV_{\bar g_{R,t}}=-t\int_{N_R}\langle\Ric_{\widetilde g_R},h\rangle\,dV_{\widetilde g_R}+O(t^2),
\end{equation*}
while
\begin{equation*}
    4\left(\mathrm{Vol}_{\bar g_{R,t}}(N_R)-\mathrm{Vol}_{\widetilde g_R}(N_R)\right)=2t\int_{N_R}\tr_{\widetilde g_R}h\,dV_{\widetilde g_R}+O(t^2).
\end{equation*}
Lemma \ref{lem-closedconformal} then gives
\begin{equation*}
    4\left(\mathrm{Vol}_{\widetilde g_{R,t}}(N_R)-\mathrm{Vol}_{\widetilde g_R}(N_R)\right)\leq t\int_{N_R}\langle\Ric_{\widetilde g_R}+2\widetilde g_R,h\rangle\,dV_{\widetilde g_R}+Ct^2.
\end{equation*}
Adding this to \eqref{eq-dim3vol}, and using $\mathrm{Vol}_{\widetilde g_{R,t}}(N_R)\geq\mathrm{Vol}_{g_Y}(Y)+V_3\|\widehat M\|$, we obtain
\begin{equation*}
\begin{split}
    4V_3\|\widehat M\|&\leq4\left(\mathrm{Vol}_{\widetilde g_{R,t}}(N_R)-\mathrm{Vol}_{g_Y}(Y)\right)\\
    &\leq t\int_{N_R}\langle\Ric_{\widetilde g_R}+2\widetilde g_R,h\rangle\,dV_{\widetilde g_R}+Ct^2+\mu_R+Ce^{-2(\tau-1)R}.
\end{split}
\end{equation*}
As $R\to\infty$, we have $\mu_R\to\m_{VR}(M,g)=4V_3\|\widehat M\|$, and the integral converges to $\int_M\langle\Ric_g+2g,h\rangle\,dV_g$ since $\widetilde g_R\to g$ in $C^2$ on the support of $h$. Therefore
\begin{equation*}
    0\leq t\int_M\langle\Ric_g+2g,h\rangle\,dV_g+Ct^2,
\end{equation*}
for all sufficiently small $|t|$ of either sign, which implies 
\begin{equation*}
    \left|\int_M\langle\Ric_g+2g,h\rangle\,dV_g\right|\leq C|t|.
\end{equation*}
Taking $t\to0$ and since $h$ is arbitrary, we have $\Ric_g=-2g$. Rigidity then follows from the rigidity of hyperbolic space as the unique conformally compact Einstein manifold with round conformal infinity (see Theorem 1.7 of \cite{LiQingShi2017} and Theorem 1 of \cite{Raulot2019}).
\end{proof}

\begin{rem}
The argument above shows that $\m_{VR}(M,g)\geq0$ in dimension $n$ whenever it holds that every metric with $\scal\geq-n(n-1)$ on a connected sum $Y\#P$ of a closed hyperbolic $n$-manifold $(Y,g_Y)$ and a closed $n$-manifold $P$ has volume at least $\mathrm{Vol}_{g_Y}(Y)$ (cf. \cite{Deng2025} and Conjecture 4.3 of \cite{ChenJin2026}).
\end{rem}

\section{The VR positive mass theorem with corners}\label{sec-corners}

In this section we show that the positive mass theorem for the volume-renormalised mass extends to manifolds with corners, on any manifold where it holds for smooth metrics, such as any $3$-manifold by Theorem \ref{thm-dim3PMT}. To state the main result, we will simply say that \pmt holds for a manifold $M$ if $\m_{VR}(M,\widehat g)\geq0$ for every smooth metric $\widehat g$ on $M$ that is asymptotically hyperbolic of order greater than $\frac{n-1}{2}$ and satisfies $\scal_{\widehat g}\geq-n(n-1)$ and $\scal_{\widehat g}+n(n-1)\in L^1(M)$.

The proof follows Miao's corner-smoothing technique \cite{Miao2002}, which was carried out in the asymptotically hyperbolic setting by Bonini and Qing \cite{BoniniQing2008} to prove the positive mass theorem for the usual asymptotically hyperbolic mass on manifolds with corners. Here we show that this construction can be used to smooth the metric in the same way, while controlling the change in the volume-renormalised mass.

Throughout this section, let $(M,g_-,g_+)$ denote a manifold with corners along $\Sigma$ as in Definition \ref{defn-corners}, where $(M_+,g_+)$ is asymptotically hyperbolic of order $\tau>\frac{n-1}{2}$ with $\scal_{g_+}+n(n-1)\in L^1(M_+)$, $\scal_{g_\pm}\geq-n(n-1)$ and $H_-\geq H_+$. We will also simply write $g$ to denote the metric equal to $g_\pm$ on $M_\pm$. To properly state the corner-smoothing result of Miao that we will make use of \cite{Miao2002}, we consider a neighbourhood $\Sigma\times(-t_0,t_0)$ of $\Sigma$. Here $t\leq0$ is in $M_-$ and $t\geq0$ is in $M_+$, and the metric can be expressed as
\begin{equation*}
    g=dt^2+\gamma_t,
\end{equation*}
where $\gamma_t$ is smooth on $(-t_0,0]$ and on $[0,t_0)$, with $\gamma_0$ the metric induced on $\Sigma$.
\begin{prop}[Cf. Proposition 3.1 of \cite{Miao2002}]\label{prop-Miao}
    A manifold with corners can be smoothed to a family of smooth metrics $g_\delta$ for $\delta$ sufficiently small so that $g_\delta\to g$ uniformly, $g_\delta=g$ outside of $U_\delta=\Sigma\times(-\frac{\delta}{2},\frac{\delta}{2})$, and the scalar curvature $\scal_\delta$ of $g_\delta$ satisfies
    \begin{align}
        \scal_\delta&=O(1),\text{ on } \Sigma\times \left\{\frac{\delta^2}{100}<|t|\leq\frac{\delta}{2}\right\}\\
        \scal_\delta&=O(1)+\left(H_--H_+\right)\frac{100}{\delta^2}\phi\left(\frac{100t}{\delta^2}\right)\text{ on }\Sigma\times\left[-\frac{\delta^2}{100},\frac{\delta^2}{100}\right],
    \end{align}
    where $\phi\geq0$ is a fixed standard mollifier with support in $[-1,1]$, and $O(1)$ means bounded independently of $\delta$.
\end{prop}
\begin{rem}
In \cite{Miao2002}, the metrics $g_\pm$ are only assumed to be $C^2$ and therefore the $g_\delta$ obtained is also only $C^2$. However, it is clear that the argument works for smooth metrics, resulting in $g_\delta$ also being smooth.
\end{rem}

We first note that $\mathrm{Vol}_{g_\delta}(U_\delta)\to0$ as $\delta\to0$, and in particular for any compact set $\Omega$ enclosing the corner, we have $\mathrm{Vol}_{g_\delta}(\Omega)\to\mathrm{Vol}_{g}(\Omega)$. Furthermore, since $g=g_\delta$ outside of a compact set, the boundary term at infinity in the definition of the volume-renormalised mass is the same for both metrics. Therefore we have $\m_{VR}(g_\delta)\to\m_{VR}(g)$ as $\delta\to0$.

If $\scal_{g_\delta}\geq -n(n-1)$ then we would be done, but in general the smoothing process can decrease the scalar curvature below $-n(n-1)$. However, by Proposition \ref{prop-Miao}, since $H_-\geq H_+$ and $\phi\geq0$, the negative part of $\scal_{g_\delta}+n(n-1)$ is bounded independently of $\delta$ and supported in $U_\delta$. In particular, we can fix a smooth function $f_\delta\geq0$ supported in $U_{2\delta}$, bounded independently of $\delta$, with $\scal_{g_\delta}+f_\delta\geq-n(n-1)$. Since $\mathrm{Vol}_{g_\delta}(U_{2\delta})\leq C\delta$, we have
\begin{equation}\label{eq-Rminus}
    \|f_\delta\|_{L^{n/2}}\leq C \delta^{2/n}.
\end{equation}
Still following \cite{Miao2002} and \cite{BoniniQing2008} we find a conformal factor to push the scalar curvature back up, while the volume-renormalised mass only changes by a small amount that tends to zero as $\delta$ goes to zero. In fact, we can explicitly use the following lemma of Bonini and Qing.
\begin{lem}[Cf. Lemma 1.2 of \cite{BoniniQing2008}]\label{lem-BQ}
    Let $(M,g)$ be a Riemannian manifold, let $f$ be a function with $\scal_g+f\geq-n(n-1)$, and suppose $\varphi$ is a non-negative solution of
    \begin{equation}\label{eq-BQ}
        -\Delta\varphi+n\varphi-\frac{n-2}{4(n-1)}f\varphi=\frac{n-2}{4(n-1)}f.
    \end{equation}
    Then the scalar curvature of $g_\varphi=(\varphi+1)^{4/(n-2)}g$ satisfies
    \begin{equation}
        \scal_{g_\varphi}\geq-n(n-1).
    \end{equation}
\end{lem}
Bonini and Qing state this with $f$ the negative part of $\scal_g+n(n-1)$, but their proof only uses $\scal_g+f\geq-n(n-1)$.
\begin{prop}\label{prop-conformalfactor}
    Fix $\varepsilon\in(0,1-\alpha)$. For all sufficiently small $\delta$, \eqref{eq-BQ} with $g=g_\delta$ and $f=f_\delta$ has a non-negative solution $\varphi_\delta\in C^{2,\alpha}_{n-\varepsilon}$ satisfying $\|\varphi_\delta\|_{L^\infty}\to0$ and $\|\varphi_\delta\|_{L^1}\to0$ as $\delta\to0$.
\end{prop}
\begin{proof}
We continue to follow the arguments of Miao \cite{Miao2002}, and Bonini and Qing \cite{BoniniQing2008}. First recall that the Sobolev inequality holds on asymptotically hyperbolic manifolds (see, for example, Lemma~3.6 of \cite{Lee2006}), namely
\begin{equation}
\|v\|_{L^{2n/(n-2)}}\leq C\|v\|_{H^1}
\end{equation}
for all $v\in H^1(M)$, where the norms are taken with respect to $\mb$ (extended smoothly to all of $M$). As above, $C$ denotes a constant independent of $\delta$ that may change from line to line.

Since $g_\delta\to g$ uniformly and $g-\mb\to0$ at infinity, $g_\delta$ is uniformly equivalent to $\mb$ independently of $\delta$, so the same inequality holds on $(M,g_\delta)$ with the constant remaining independent of $\delta$. Combining this with H\"older's inequality gives
\begin{equation}\label{eq-HolderSobolev}
    \int_Mf_\delta v^2\,dV_{g_\delta}\leq\|f_\delta\|_{L^{n/2}}\|v\|_{L^{2n/(n-2)}}^2\leq C\|f_\delta\|_{L^{n/2}}\|v\|_{H^1}^2
\end{equation}
for all $v\in H^1$. It follows that
\begin{align*}
    \left(1-C\|f_\delta\|_{L^{n/2}}\right)\|v\|_{H^1}^2&\leq\|v\|_{H^1}^2-\frac{n-2}{4(n-1)}\int_Mf_\delta v^2\,dV_{g_\delta}\\
    &\leq\int_M\left(|\nabla v|^2+nv^2-\frac{n-2}{4(n-1)}f_\delta v^2\right)dV_{g_\delta}.
\end{align*}
By \eqref{eq-Rminus}, we have $C\|f_\delta\|_{L^{n/2}}\leq\frac12$ for $\delta$ sufficiently small, so the bilinear form
\begin{equation*}
    B(v,w)=\int_M\left(\langle\nabla v,\nabla w\rangle+nvw-\frac{n-2}{4(n-1)}f_\delta vw\right)dV_{g_\delta}
\end{equation*}
associated with \eqref{eq-BQ} is coercive on $H^1$. By the Cauchy--Schwarz inequality and \eqref{eq-HolderSobolev}, we have
\begin{align*}
    |B(v,w)|&\leq\int_M\left(|\nabla v||\nabla w|+n|v||w|\right)dV_{g_\delta}\\
    &\quad+\frac{n-2}{4(n-1)}\left(\int_Mf_\delta v^2\,dV_{g_\delta}\right)^{1/2}\left(\int_Mf_\delta w^2\,dV_{g_\delta}\right)^{1/2}\\
    &\leq\left(n+C\|f_\delta\|_{L^{n/2}}\right)\|v\|_{H^1}\|w\|_{H^1},
\end{align*}
so it is also bounded on $H^1$. Since $f_\delta\in L^{2n/(n+2)}$, the right-hand side of \eqref{eq-BQ} also defines a bounded linear functional on $H^1$, so it follows by Lax--Milgram that \eqref{eq-BQ} has a unique weak solution $\varphi_\delta\in H^1$. Integrating \eqref{eq-BQ} against $\varphi_\delta$, we have
\begin{align*}
    \frac12\|\varphi_\delta\|_{H^1}^2&\leq B(\varphi_\delta,\varphi_\delta)=\frac{n-2}{4(n-1)}\int_Mf_\delta\varphi_\delta\,dV_{g_\delta}\\
    &\leq\frac{n-2}{4(n-1)}\|f_\delta\|_{L^{2n/(n+2)}}\|\varphi_\delta\|_{L^{2n/(n-2)}}\leq C\|f_\delta\|_{L^{2n/(n+2)}}\|\varphi_\delta\|_{H^1},
\end{align*}
where we first use coercivity then apply H\"older and Sobolev inequalities. Since $f_\delta$ is bounded independently of $\delta$ and supported in $U_{2\delta}$, we see $\varphi_\delta$ satisfies
\begin{equation}\label{eq-H1bound}
    \|\varphi_\delta\|_{H^1}\leq C\|f_\delta\|_{L^{2n/(n+2)}}\leq C\,\mathrm{Vol}_{g_\delta}(U_{2\delta})^{\frac{n+2}{2n}}\leq C\delta^{\frac{n+2}{2n}}.
\end{equation}
To show $\varphi_\delta\geq0$, we integrate \eqref{eq-BQ} against $\varphi_\delta^-=\max\{-\varphi_\delta,0\}$, which gives
\begin{align*}
    \int_M\Big(|\nabla\varphi_\delta^-|^2+n(\varphi_\delta^-)^2-\frac{n-2}{4(n-1)}\,&\,f_\delta(\varphi_\delta^-)^2\Big)dV_{g_\delta}\\
    &=-\frac{n-2}{4(n-1)}\int_Mf_\delta\varphi_\delta^-\,dV_{g_\delta}\leq0,
\end{align*}
and therefore $\varphi_\delta\geq0$. We note also that $\varphi_\delta$ is smooth by elliptic regularity. Furthermore, since $f_\delta$ is bounded independently of $\delta$, standard elliptic theory (see, for example, Theorem 8.17 of \cite{GilbargTrudinger}) gives, for any $q>\frac n2$,
\begin{equation*}
    \|\varphi_\delta\|_{L^\infty}\leq C\left(\|\varphi_\delta\|_{L^{2n/(n-2)}}+\|f_\delta\|_{L^q}\right)\leq C\left(\delta^{\frac{n+2}{2n}}+\delta^{\frac1q}\right),
\end{equation*}
where the second inequality follows from \eqref{eq-H1bound} combined with the Sobolev inequality, and again uses the fact that $f_\delta$ is bounded and supported in $U_{2\delta}$. The constant in the first inequality is independent of $\delta$, since it depends only on the ellipticity constant and on bounds for the coefficients of \eqref{eq-BQ} written in divergence form in a fixed collection of coordinate balls, and these bounds are uniform in $\delta$ since $g_\delta\to g$ uniformly. From this we conclude that $\|\varphi_\delta\|_{L^\infty}\to0$ as $\delta\to0$.

We next show that $\varphi_\delta\in C^{2,\alpha}_{n-\varepsilon}$. It is well known that the operator $-\Delta_{g_\delta}+n:C^{2,\alpha}_\mu\to C^{0,\alpha}_\mu$ is an isomorphism for $\mu\in(-1,n)$ (see, for example Theorem~C and Proposition~E of \cite{Lee2006}). We write \eqref{eq-BQ} as
\begin{equation*}
    (-\Delta_{g_\delta}+n)\varphi_\delta=\frac{n-2}{4(n-1)}f_\delta(1+\varphi_\delta).
\end{equation*}
Since $\varphi_\delta$ and $f_\delta$ are smooth and $f_\delta$ has compact support, the right-hand side lies in $C^{0,\alpha}_{n-\varepsilon}$, so there is $\widetilde\varphi_\delta\in C^{2,\alpha}_{n-\varepsilon}$ satisfying
\begin{equation*}
    (-\Delta_{g_\delta}+n)\widetilde\varphi_\delta=\frac{n-2}{4(n-1)}f_\delta(1+\varphi_\delta).
\end{equation*}
Since $C^{2,\alpha}_{n-\varepsilon}\subset H^1$,  $\varphi_\delta-\widetilde\varphi_\delta\in H^1$ is a weak solution of $(-\Delta_{g_\delta}+n)(\varphi_\delta-\widetilde\varphi_\delta)=0$, which gives us
\begin{equation*}
    \int_M\left(|\nabla(\varphi_\delta-\widetilde\varphi_\delta)|^2+n(\varphi_\delta-\widetilde\varphi_\delta)^2\right)dV_{g_\delta}=0,
\end{equation*}
so $\varphi_\delta=\widetilde\varphi_\delta$, and therefore $\varphi_\delta\in C^{2,\alpha}_{n-\varepsilon}$.

It remains to show $\|\varphi_\delta\|_{L^1}\to0$, which follows from an argument similar to the proof of Lemma~4.2 of \cite{Miao2002}. Since $\varphi_\delta\in C^{2,\alpha}_{n-\varepsilon}$, the flux of $\nabla\varphi_\delta$ through $S_R$ is $O(e^{(n-1)R}e^{-(n-\varepsilon)R})=O(e^{-(1-\varepsilon)R})$, so the divergence theorem shows that $\Delta_{g_\delta}\varphi_\delta$ integrates to zero, and therefore \eqref{eq-BQ} gives 
\begin{equation*}
    n\int_M\varphi_\delta\,dV_{g_\delta}=\frac{n-2}{4(n-1)}\int_Mf_\delta(1+\varphi_\delta)\,dV_{g_\delta}\leq C\,\mathrm{Vol}_{g_\delta}(U_{2\delta})\leq C\delta,
\end{equation*}
so $\|\varphi_\delta\|_{L^1}\to0$ as $\delta\to0$.
\end{proof}

By Lemma \ref{lem-BQ} and Proposition \ref{prop-conformalfactor}, the metric $\widehat g_\delta=(1+\varphi_\delta)^{4/(n-2)}g_\delta$ is smooth, satisfies $\scal_{\widehat g_\delta}\geq-n(n-1)$ and is asymptotically hyperbolic of order $\min\{\tau,n-\varepsilon\}>\frac{n-1}{2}$. Here the conformal compactification is of class $C^{2,\alpha}$ because $\varepsilon<1-\alpha$ gives $n-\varepsilon>2+\alpha$, so $\varphi_\delta$ extends to a $C^{2,\alpha}$ function on the compactification by Lemma~3.7 of \cite{Lee2006}. Furthermore, $\scal_{\widehat g_\delta}+n(n-1)$ is integrable, since $\scal_g+n(n-1)$ and $\varphi_\delta$ are. The assumptions for the positive mass theorem hold for $\widehat g_\delta$, which allows us to establish the main result of this section.
\begin{thm}[Cf. Theorem \ref{thm-introcorners}]\label{thm-cornersPMT}
    Let $(M,g_-,g_+)$ be a manifold with corners along $\Sigma$, where $(M_+,g_+)$ is asymptotically hyperbolic of order $\tau>\frac{n-1}{2}$ with $\scal_{g_+}+n(n-1)\in L^1(M_+)$. Assume that $\scal_{g_\pm}\geq-n(n-1)$ and $H_-\geq H_+$ on $\Sigma$. If \pmt holds for $M$, then $\m_{VR}(M,g_-,g_+)\geq0$.
\end{thm}
\begin{proof}
Let $g_\delta$, $\varphi_\delta$ and $\widehat g_\delta=(1+\varphi_\delta)^{4/(n-2)}g_\delta$ be as above. By construction, \pmt implies $\m_{VR}(\widehat g_\delta)\geq0$ for all sufficiently small $\delta$, so we compare $\m_{VR}(\widehat g_\delta)$ to $\m_{VR}(g_\delta)$.

The surface integrals in the definition of $\m_{VR}$ for $\widehat g_\delta$ and $g_\delta$ differ by a quantity tending to zero, because the integrand for the surface integral for $\widehat g_\delta$ is of the form
\begin{equation*}
    \nabla^{\mb}\left( (1+\varphi_\delta)^{\frac{4}{n-2}} g_\delta \right)=\nabla^{\mb}g_\delta+O(e^{-(n-\varepsilon)r}),
\end{equation*}
and $|S_R|\leq Ce^{(n-1)R}$, so the difference of the surface integrals over $S_R$ is $O(e^{-(1-\varepsilon)R})$. Turning to the renormalised volume component of the mass, we note that $dV_{\widehat g_\delta}=(1+\varphi_\delta)^{\frac{2n}{n-2}}dV_{g_\delta}$, so
\begin{equation*}
    \m_{VR}(\widehat g_\delta)-\m_{VR}(g_\delta)=2(n-1)\int_M\left((1+\varphi_\delta)^{\frac{2n}{n-2}}-1\right)dV_{g_\delta}.
\end{equation*}
For $\delta$ sufficiently small, the integrand is bounded by $C\varphi_\delta$, so
\begin{equation*}
    \m_{VR}(g_\delta)\geq\m_{VR}(\widehat g_\delta)-C\|\varphi_\delta\|_{L^1}\geq-C\|\varphi_\delta\|_{L^1}.
\end{equation*}
Since $\m_{VR}(g_\delta)\to\m_{VR}(M,g_-,g_+)$ and $\|\varphi_\delta\|_{L^1}\to0$, we conclude that $\m_{VR}(M,g_-,g_+)\geq0$.
\end{proof}
In dimension $3$, the same proof gives the lower bound of Theorem \ref{thm-dim3PMT} for manifolds with corners, since the metrics $\widehat g_\delta$ are smooth metrics on $M$ satisfying the hypotheses of Theorem \ref{thm-dim3PMT}.
\begin{cor}\label{cor-cornersdim3}
    Let $(M,g_-,g_+)$ be as in Theorem \ref{thm-cornersPMT} with $n=3$, and let $\widehat M$ be the one-point compactification of $M$. Then $\m_{VR}(M,g_-,g_+)\geq4V_3\|\widehat M\|$.
\end{cor}

\section{Proof of the volume comparison theorems}\label{sec-volcomp}
We now combine Proposition \ref{prop-QLVRineq} with Theorem \ref{thm-cornersPMT} and Corollary \ref{cor-cornersdim3} to prove Theorems \ref{thm-intro2} and \ref{thm-intromain}, respectively. We first prove Theorem \ref{thm-intro2}.

\begin{thm}\label{thm-alldim}
    Let $(\Omega,g)$ be a compact $n$-dimensional Riemannian manifold, with $\scal_g\geq-n(n-1)\kappa^2$ for some $\kappa>0$ and connected boundary $\Sigma$ with mean curvature $H>0$. Assume there exists an isometric embedding $X$ of $\Sigma$ into $\mathbb H^n_\kappa$ as a strictly convex hypersurface, bounding a domain $\Omega_o$ and with mean curvature $H_o$.
    
    If \pmt holds for $\Omega\cup_\Sigma(\Sigma\times[0,\infty))$, then
    \begin{equation*}
        \mathrm{Vol}_g(\Omega)-\frac{1}{\kappa^2(n-1)}\int_{\Sigma}H\,dA\geq\mathrm{Vol}_{\mb_\kappa}(\Omega_o)-\frac{1}{\kappa^2(n-1)}\int_{\Sigma}H_o\,dA.
    \end{equation*}
\end{thm}
\begin{proof}
As usual, it suffices to prove $\kappa=1$ since the general statement follows by scaling. Proposition \ref{prop-QLVRineq} gives $\m_V(\Omega,g;X)\geq\m_{VR}(\Omega\cup_\Sigma M_+,g,g_u)$, which is non-negative by Theorem \ref{thm-cornersPMT}, since $\scal_{g_u}=-n(n-1)$ and the mean curvatures of $\Sigma$ with respect to $g$ and $g_u$ agree.
\end{proof}
For the equality case in dimension $3$, we also need the following version of Lemma \ref{lem-closedconformal} for compact manifolds with boundary.
\begin{lem}\label{lem-conformalbdry}
    Let $(\Omega,\bar g)$ be a compact Riemannian $n$-manifold with connected boundary $\Sigma$, and let $X$ be an isometric embedding of $\Sigma$ into $\mathbb H^n$ whose image bounds a domain. Let $\psi$ be a smooth function on $\Omega$ with $\max|\psi|\leq\frac12n(n-1)$. Then there is a smooth function $w>0$ on $\Omega$ with $w=1$ on $\Sigma$ and $|w-1|\leq C\max|\psi|$, such that $\widetilde g=w^{4/(n-2)}\bar g$ satisfies \eqref{eq-closedscal} and
    \begin{equation*}
        \left|\m_V(\Omega,\widetilde g;X)-\m_V(\Omega,\bar g;X)+\int_\Omega\psi\,dV_{\bar g}\right|\leq C(\max|\psi|)^2\,\mathrm{Vol}_{\bar g}(\supp\psi),
    \end{equation*}
    where $C$ depends only on $n$.
\end{lem}
\begin{proof}
The proof of Lemma \ref{lem-closedconformal} applies verbatim with only a few small changes, which we describe here. Since $w_-\leq1\leq w_+$, the method of sub- and supersolutions for the Dirichlet problem gives a solution $w$ of \eqref{eq-closedPDE} with $w=1$ on $\Sigma$ and $w_-\leq w\leq w_+$. In particular, $\widetilde g$ induces the same metric on $\Sigma$ as $\bar g$ so $\m_V(\Omega,\widetilde g;X)$ is defined. Multiplying \eqref{eq-closedPDE} by $w$ and integrating by parts will produce the boundary term $\frac{4(n-1)}{n-2}\int_\Sigma\partial_\nu w\,dA$, where $\nu$ is the outward unit normal. Since $w=1$ on $\Sigma$, the mean curvatures of $\Sigma$ with respect to $\widetilde g$ and $\bar g$ satisfy $H_{\widetilde g}=H_{\bar g}+\frac{2(n-1)}{n-2}\partial_\nu w$, so this boundary term is $2\int_\Sigma(H_{\widetilde g}-H_{\bar g})\,dA$. By \eqref{eq-qlmX}, it follows that \eqref{eq-closedvolid} holds with its left-hand side replaced by
\begin{equation*}
    \m_V(\Omega,\widetilde g;X)-\m_V(\Omega,\bar g;X)+\int_\Omega\psi\,dV_{\bar g}.
\end{equation*}
Multiplying \eqref{eq-closedPDE} by $w-1$ produces no boundary term since $w=1$ on $\Sigma$, and the rest of the proof is unchanged.
\end{proof}
We are now in a position to prove Theorem \ref{thm-intromain}.
\begin{cor}\label{cor-dim3}
    Let $(\Omega,g)$ be a compact $3$-manifold with $\scal_g\geq-6\kappa^2$ for some $\kappa>0$, whose boundary $\Sigma$ is a sphere with positive mean curvature $H$ and Gauss curvature $K>-\kappa^2$, and let $\widehat\Omega$ be the closed manifold obtained by gluing a ball to $\Omega$ along $\Sigma$. Then
    \begin{equation}\label{eq-maincor}
        \mathrm{Vol}_g(\Omega)-\frac1{2\kappa^2}\int_{\Sigma}H\,dA\geq \mathrm{Vol}_{\mb_\kappa}(\Omega_o)-\frac1{2\kappa^2}\int_{\partial \Omega_o}H_o\,dA+\frac{V_3}{\kappa^3}\|\widehat\Omega\|,
    \end{equation}
    where $\Omega_o\subset\mathbb H^3_\kappa$ is the domain bounded by the isometric embedding of $\Sigma$ into $\mathbb H^3_\kappa$ and $H_o$ is the mean curvature of $\partial\Omega_o$, with equality if and only if $(\Omega,g)$ is isometric to $(\Omega_o,\mb_\kappa)$.
\end{cor}
\begin{proof}
We again work with the case $\kappa=1$ since the general case follows by scaling. Classical work of Pogorelov \cite{Pogorelov1964} ensures that $\Sigma$ admits an isometric embedding $X$ into $\mathbb H^3$, which is strictly convex and unique up to isometries of $\mathbb H^3$. Let $(\Omega\cup_\Sigma M_+,g,g_u)$ be the manifold with corners constructed from $X$ in Section \ref{sec-exts}. By Proposition \ref{prop-QLVRineq}, it is asymptotically hyperbolic of order $3$, satisfies $\scal_{g_u}=-6$, and the mean curvatures of $\Sigma$ with respect to $g$ and $g_u$ agree, so Corollary \ref{cor-cornersdim3} applies to it. Gluing a ball to its end gives $\widehat\Omega$, and then by Proposition \ref{prop-QLVRineq} and Corollary \ref{cor-cornersdim3} we have
\begin{equation*}
\m_V(\Omega,g;X)\geq\m_{VR}(\Omega\cup_\Sigma M_+,g,g_u)\geq4V_3\|\widehat\Omega\|,
\end{equation*}
which is exactly \eqref{eq-maincor}.

We now turn to rigidity, which follows as in the proof of Theorem \ref{thm-dim3PMT}, with Lemma \ref{lem-conformalbdry} in place of Lemma \ref{lem-closedconformal}. Suppose that equality holds in \eqref{eq-maincor}, so $\m_V(\Omega,g;X)=4V_3\|\widehat\Omega\|$. Let $h$ be a smooth symmetric $2$-tensor with compact support in the interior of $\Omega$, so that $g+th$ defines a metric on $\Omega$ for sufficiently small $|t|$. Furthermore, $\psi_t=\scal_{g+th}-\scal_g$ is supported in the support of $h$ and satisfies $\max|\psi_t|\leq C|t|$. In particular, taking $|t|$ sufficiently small ensures $\max|\psi_t|\leq3$, so Lemma \ref{lem-conformalbdry} can be applied.

Let $w_t$ be given by Lemma \ref{lem-conformalbdry} with $\bar g=g+th$ and $\psi=\psi_t$, and let $g_t=w_t^4(g+th)$, which induces the same metric on $\Sigma$ as $g$. By \eqref{eq-closedscal}, we have that $\scal_{g_t}+6$ is a positive multiple of $\scal_g+6\geq0$. Furthermore, $w_t-1$ vanishes on $\Sigma$ and $\Delta_{g+th}w_t=O(t)$ by \eqref{eq-closedPDE}, so boundary elliptic estimates ensure $\partial_\nu w_t=O(t)$ and therefore the mean curvature $H+4\partial_\nu w_t$ of $\Sigma$ with respect to $g_t$ is positive for $|t|$ small. The inequality \eqref{eq-maincor} applied to $g_t$ therefore gives $\m_V(\Omega,g_t;X)\geq4V_3\|\widehat\Omega\|$. Taylor expanding $\psi_t$ in $t$, we obtain $\psi_t=t\,D_g\scal[h]+O(t^2)$, where $D_g\scal$ is the linearised scalar curvature (cf.\ \eqref{eq-linscal}). Since $h$ has compact support in the interior of $\Omega$, integrating the linearised scalar curvature over $\Omega$ and noting that $dV_{g+th}$ differs from $dV_g$ by $O(t)$, we find
\begin{equation*}
    \int_\Omega\psi_t\,dV_{g+th}=-t\int_\Omega\langle\Ric_g,h\rangle\,dV_g+O(t^2),
\end{equation*}
while
\begin{equation*}
\begin{split}
    \m_V(\Omega,g+th;X)-\m_V(\Omega,g;X)&=4\left(\mathrm{Vol}_{g+th}(\Omega)-\mathrm{Vol}_g(\Omega)\right)\\
    &=2t\int_\Omega\tr_gh\,dV_g+O(t^2).
\end{split}
\end{equation*}
Lemma \ref{lem-conformalbdry} then gives
\begin{equation*}
    0\leq\m_V(\Omega,g_t;X)-4V_3\|\widehat\Omega\|\leq t\int_\Omega\langle\Ric_g+2g,h\rangle\,dV_g+Ct^2,
\end{equation*}
for all sufficiently small $|t|$, which implies
\begin{equation*}
    \left|\int_\Omega\langle\Ric_g+2g,h\rangle\,dV_g\right|\leq C|t|,
\end{equation*}
and therefore $\Ric_g=-2g$.

It remains to show that $(\Omega,g)$ is isometric to $(\Omega_o,\mb)$, for which we can recall the proof of Proposition~2.4 of \cite{ShiTam2007}. Since $g$ is hyperbolic, the Gauss equation and $H>0$ show that $\Sigma$ is a strictly convex sphere in $(\Omega,g)$, so $(\Omega,g)$ is isometric to a convex domain in $\mathbb H^3$ bounded by an isometric copy of $\Sigma$, which by the uniqueness of the isometric embedding is $\Omega_o$.
\end{proof}

\section{Large sphere limit of the volume mass}\label{sec-largesphere} 
In this section we prove Theorem \ref{intro-largesphere}, which states that the large sphere limit of $\m_V$ is equal to $\m_{VR}$, justifying viewing it as a quasi-local version of the volume-renormalised mass. This is analogous to the large sphere limits of the Brown--York mass \cite{FanShiTam2009} and its asymptotically hyperbolic analogue \cite{KwongTam2013}. We view this result as being of independent interest, but remark that it shows that Conjecture \ref{conj1} implies the positivity of the volume-renormalised mass, essentially the converse of Theorem \ref{thm-alldim}.

Throughout this section, we take $(M,g)$ to be asymptotically hyperbolic of order $\tau>\frac{n-1}{2}$ and satisfying $\scal_g+n(n-1)\in L^1(M)$. As in Section \ref{sec-setup}, we identify $M\setminus K$ with $E_{R_0}$ and write $e=g-\mb$ there, so that $|e|_{\mb}+|\nabla^{\mb}e|_{\mb}\leq Ce^{-\tau r}$. We denote by $\gamma_R$ and $\bar\gamma_R=\sinh^2(R)\sigma$ the metrics induced by $g$ and $\mb$ on large spheres $S_R$.

We additionally require an assumption on the asymptotic roundness of $\gamma_R$,
\begin{equation}\label{eq-compactdecay}
    \left\|\sinh^{-2}(R)\gamma_R-\sigma\right\|_{C^{4,\alpha}(\mathbb S^{n-1},\sigma)}\leq Ce^{-\tau R},
\end{equation}
which we assume throughout this section. This holds for example if $\tau$ is an integer and $g$ is asymptotically hyperbolic of order $\tau$ in the sense of Definition~2.1 in \cite{CortierDahlGicquaud2026}, which requires the conformal compactification to be smooth up to the boundary. The asymptotically hyperbolic metrics of Wang \cite{Wang2001} used in \cite{KwongTam2013} are of this type with $\tau=n$. Condition \eqref{eq-compactdecay} is stronger than the decay assumed in Section \ref{sec-setup}, since there derivatives along $S_R$ are measured with respect to $\mb$ rather than $\sigma$. With respect to $\mb$, the sphere $S_R$ has mean curvature $\widehat H_R=(n-1)\coth(R)$, and we write $H_R$ for its mean curvature with respect to $g$.

For an embedding $X$ of a closed manifold into $\mathbb H^n$ whose image bounds a domain $\Omega_X$, we write
\begin{equation}\label{eq-J}
    J(X)=2\int H\,dA-2(n-1)\mathrm{Vol}_{\mb}(\Omega_X),
\end{equation}
where $H$ is the mean curvature of the image with respect to the outward unit normal and $dA$ is the induced area element, so that by \eqref{eq-qlmX}, for an isometric embedding $X_R$ of $(S_R,\gamma_R)$ into $\mathbb H^n$,
\begin{equation*}
    \m_V(\Omega_R,g;X_R)=J(X_R)-2\int_{S_R}H_R\,dA_{\gamma_R}+2(n-1)\mathrm{Vol}_g(\Omega_R).
\end{equation*}

Since $X_R$ is not explicit, we compute $J(X_R)$ by integrating the derivative of $J$ along a family of embeddings starting at the inclusion of $S_R$. For this we connect $\bar\gamma_R$ and $\gamma_R$ through the metrics $\gamma_{R,t}=(1-t)\bar\gamma_R+t\gamma_R$, $t\in[0,1]$.

Note that when $n=3$, each $\gamma_{R,t}$ has positive Gauss curvature for sufficiently large $R$, so it admits a unique (up to isometries of $\mathbb H^3$) convex isometric embedding $X_{R,t}$ into $\mathbb H^3$ by classical work of Pogorelov \cite{Pogorelov1964}. The proof of Theorem~16 of \cite{LinWang2014} obtains the embedding of a metric $C^{2,\alpha}$-close to $\gamma_{R,t_0}$ as the fixed point of a contraction on a ball in $C^{2,\alpha}$ that depends smoothly on the metric. Therefore, near each $t_0\in[0,1]$, these embeddings can be chosen to form a $C^1$ family, by which we mean $C^1$ in $t$ with values in $C^{2,\alpha}$. Since $J$ is invariant under isometries of $\mathbb H^3$, $J(X_{R,t})$ depends only on $t$, so these local choices suffice to differentiate it in $t$. When $n\geq4$, a metric close to $\bar\gamma_R$ is in general not isometrically embeddable in $\mathbb H^n$, so in order to define $\m_V$ for large spheres we need an additional assumption. Specifically, we assume that for all sufficiently large $R$ there exists a $C^1$ family of isometric embeddings $X_{R,t}$ of $(S_R,\gamma_{R,t})$ into $\mathbb H^n$, $t\in[0,1]$, with $X_{R,0}$ the inclusion of $S_R$. In both cases we set $X_R=X_{R,1}$.

When $n=3$, we have $J(X)=-4\left(\mathrm{Vol}_{\mb}(\Omega_X)-\frac12\int H\,dA\right)$, which is $-4$ times the dual volume of $\Omega_X$ defined in Definition~2.1 of \cite{mazzoli2021dual}. Furthermore, the first variation of $J(X)$ is the smooth dual Schl\"afli formula given by Mazzoli (Proposition~2.5 of \cite{mazzoli2021dual}).
\begin{lem}\label{lem-dualSchlafli}
    Let $X_t$ be a $C^1$ family of embeddings of a closed manifold into $\mathbb H^n$, with induced metrics $\gamma_t$, second fundamental forms $A_t$ and mean curvatures $H_t$. Then
    \begin{equation}\label{eq-dualSchlafli}
        \frac{d}{dt}J(X_t)=\int\langle H_t\gamma_t-A_t,\partial_t\gamma_t\rangle\,dA_t.
    \end{equation}
\end{lem}
\begin{proof}
This follows as in dimension $3$, which is Proposition~2.5 of \cite{mazzoli2021dual}. We recall it here using our own conventions and notation as the proof is brief. By the smooth Schl\"afli formula (see Theorem 1 of \cite{RivinSchlenker1999}), we have
\begin{equation*}
    (n-1)\frac{d}{dt}\mathrm{Vol}_{\mb}(\Omega_{X_t})=\int\left(\partial_tH_t+\frac12\langle A_t,\partial_t\gamma_t\rangle\right)dA_t,
\end{equation*}
while the variation of the total mean curvature is given by
\begin{equation*}
    \frac{d}{dt}\int H_t\,dA_t=\int\left(\partial_tH_t+\frac12H_t\tr_{\gamma_t}\partial_t\gamma_t\right)dA_t.
\end{equation*}
Combining these gives \eqref{eq-dualSchlafli} for smooth families, and the case of a $C^1$ family in the above sense follows by approximation.
\end{proof}

The next lemma shows that the embeddings $X_{R,t}$ are close to round in the sense of their second fundamental forms. Note that the sphere $S_R$ has second fundamental form $A_R=\coth(R)\bar\gamma_R$ in $\mathbb H^n$. 
\begin{lem}\label{lem-pinching}
    There are constants $C$ and $R_1$ such that for all $R\geq R_1$ and $t\in[0,1]$, the second fundamental form $A_{R,t}$ of $X_{R,t}$ satisfies
    \begin{equation*}
        \left|A_{R,t}-\coth(R)\gamma_{R,t}\right|_{\gamma_{R,t}}\leq\begin{cases}Ce^{-(\tau+2)R/2}, & n=3,\\ Ce^{-(\tau+2)R}, & n\geq4.\end{cases}
    \end{equation*}
\end{lem}
\begin{proof}
We first write $\gamma_{R,t}=\sinh^2(R)(\sigma+q_t)$, where $q_t$ satisfies \[\|q_t\|_{C^{4,\alpha}(\mathbb S^{n-1},\sigma)}\leq Ce^{-\tau R}\] by \eqref{eq-compactdecay}. Next note that the sectional curvature of $\sigma+q_t$ is controlled by $|\sec_{\sigma+q_t}-1|\leq C\|q_t\|_{C^2(\mathbb S^{n-1},\sigma)}\leq Ce^{-\tau R}$, and therefore the sectional curvatures of $\gamma_{R,t}=\sinh^2(R)(\sigma+q_t)$ are $\sinh^{-2}(R)+O(e^{-(\tau+2)R})$.

To proceed, we consider first the case $n\geq4$ and will treat $n=3$ separately below. Denote by $\lambda_1,\ldots,\lambda_{n-1}$ the principal curvatures of $X_{R,t}$ at some point. Then by the Gauss equation, for $i\neq j$, we have for large $R$
\begin{equation*}
    \lambda_i\lambda_j=1+\sec_{\gamma_{R,t}}(e_i,e_j)=\coth^2(R)+O\left(e^{-(\tau+2)R}\right)>0,
\end{equation*}
where $e_i$ are the corresponding principal directions. Since $n\geq4$, there are at least 3 principal curvatures, and for distinct $i,j,k$ we can write $\lambda_i^2=(\lambda_i\lambda_j)(\lambda_i\lambda_k)/(\lambda_j\lambda_k)=\coth^2(R)+O(e^{-(\tau+2)R})$. Note also that since $\lambda_i\lambda_j>0$ and at $t=0$ each $\lambda_i>0$, the principal curvatures remain positive. The conclusion then follows since $|A_{R,t}-\coth(R)\gamma_{R,t}|_{\gamma_{R,t}}^2=\sum_i(\lambda_i-\coth(R))^2$.

Now let $n=3$, and let $H_{R,t}$ and $\mathring A_{R,t}$ be the mean curvature and traceless second fundamental form of $X_{R,t}$, respectively. From the Gauss equation we have
\begin{equation*}
    H_{R,t}^2=2|\mathring A_{R,t}|_{\gamma_{R,t}}^2+4\left(1+K_{\gamma_{R,t}}\right)\geq4\left(1+K_{\gamma_{R,t}}\right).
\end{equation*}
Since $K_{\gamma_{R,t}}=\sinh^{-2}(R)+O(e^{-(\tau+2)R})$, this gives \[H_{R,t}^2\geq4\coth^2(R)-Ce^{-(\tau+2)R}.\]

On the other hand, since $X_{R,t}$ is convex and $K_{\gamma_{R,t}}>0$, the maximum principle argument of Kwong and Tam \cite{KwongTam2013} (see Lemma~2.3 therein) gives the upper bound
\begin{equation*}
    H_{R,t}^2\leq\max_{S_R}\left(4\left(1+K_{\gamma_{R,t}}\right)-\frac{\Delta_{\gamma_{R,t}}K_{\gamma_{R,t}}}{K_{\gamma_{R,t}}}\right).
\end{equation*}
The first term is again $4\coth^2(R)+O(e^{-(\tau+2)R})$. For the second, since $\gamma_{R,t}=\sinh^2(R)(\sigma+q_t)$ we have
\begin{equation*}
    \frac{\Delta_{\gamma_{R,t}}K_{\gamma_{R,t}}}{K_{\gamma_{R,t}}}=\sinh^{-2}(R)\frac{\Delta_{\sigma+q_t}K_{\sigma+q_t}}{K_{\sigma+q_t}},
\end{equation*}
and $\|K_{\sigma+q_t}-1\|_{C^2(\mathbb S^2,\sigma)}\leq C\|q_t\|_{C^4(\mathbb S^2,\sigma)}\leq Ce^{-\tau R}$, so this term is $O(e^{-(\tau+2)R})$. We therefore obtain $H_{R,t}^2\leq4\coth^2(R)+Ce^{-(\tau+2)R}$.

Combining the two bounds gives $H_{R,t}=2\coth(R)+O(e^{-(\tau+2)R})$, and the Gauss equation then gives $|\mathring A_{R,t}|_{\gamma_{R,t}}^2=O(e^{-(\tau+2)R})$. The claim follows since $|A_{R,t}-\coth(R)\gamma_{R,t}|_{\gamma_{R,t}}^2=|\mathring A_{R,t}|_{\gamma_{R,t}}^2+\frac12(H_{R,t}-2\coth(R))^2$.
\end{proof}

\begin{thm}\label{thm-largesphere}
    Let $(M,g)$ be as above, and assume that the embeddings $X_{R,t}$ exist for all sufficiently large $R$ (recall this is guaranteed for $n=3$). Then
    \begin{equation*}
        \lim_{R\to\infty}\m_V(\Omega_R,g;X_R)=\m_{VR}(M,g).
    \end{equation*}
\end{thm}
\begin{proof}
Let $\mu_R$ be given by \eqref{eq-muR}, so that $\mu_R\to\m_{VR}(M,g)$, and let $a_R=|S_R|_{\gamma_R}-|S_R|_{\bar\gamma_R}$ be the difference of the areas of $S_R$ with respect to $g$ and $\mb$. Since \[J(X_{R,0})=2\int_{S_R}\widehat H_R\,dA_{\bar\gamma_R}-2(n-1)\mathrm{Vol}_{\mb}(B_R),\] we can write
\begin{equation}\begin{split}\label{eq-mass-split}
    \m_V(\Omega_R,g;X_R)-\mu_R&=\left(J(X_R)-J(X_{R,0})\right)\\
    &\quad+\bigg(2\int_{S_R}\widehat H_R\,dA_{\bar\gamma_R}-2\int_{S_R}H_R\,dA_{\gamma_R}\\
    &\qquad-\int_{S_R}\left(\div_{\mb}e-d\tr_{\mb}e\right)(\nu)\,dA_{\bar\gamma_R}\bigg).
\end{split}\end{equation}
The first term compares $X_R$ with the inclusion $X_{R,0}$ of $S_R$, both in $\mathbb H^n$, and the second compares $S_R$ in $(M,g)$ with $S_R$ in $(\mathbb H^n,\mb)$. Since $X_R$ is an isometric embedding of $(S_R,\gamma_R)$, both comparisons involve the same difference of areas $a_R$. We estimate the two terms separately, and throughout we use that $|e|_{\mb}+|\nabla^{\mb}e|_{\mb}\leq Ce^{-\tau R}$ on $S_R$ and $|S_R|_{\bar\gamma_R}\leq Ce^{(n-1)R}$.

Consider first the difference of the mean curvatures, which as in \cite{FanShiTam2009,KwongTam2013}, we take care of by Taylor expanding,
\begin{equation*}
H_R=\widehat H_R+D_{\mb}H[e]+O(e^{-2\tau R}),
\end{equation*}
where $D_{\mb}H[e]$ is the linearisation of the mean curvature of $S_R$ at $\mb$ in the direction $e$. It is well known (see, for example, \cite{AndersonKhuri2013}) that
\begin{equation*}
    D_{\mb}H[e]=\frac12\left(d\tr_{\mb}e-\div_{\mb}e\right)(\nu)-\frac12\div_{S_R}\left(e(\nu,\cdot)^T\right)-\frac12\langle A_R,e^T\rangle,
\end{equation*}
where $e^T$ is the restriction of $e$ to $S_R$. Making use of $A_R=\coth(R)\bar\gamma_R$, $\widehat H_R=(n-1)\coth(R)$ and
\begin{equation*}
    dA_{\gamma_R}=dA_{\bar\gamma_R}+\frac12\tr_{\bar\gamma_R}e^TdA_{\bar\gamma_R}+O(e^{-2\tau R})\,dA_{\bar\gamma_R},    
\end{equation*}
we obtain
\begin{equation*}
\begin{split}
    H_R\,dA_{\gamma_R}=\bigg(&\widehat H_R+\frac12\left(d\tr_{\mb}e-\div_{\mb}e\right)(\nu)-\frac12\div_{S_R}\left(e(\nu,\cdot)^T\right)\\
    &+\frac{n-2}{2}\coth(R)\tr_{\bar\gamma_R}e^T+O(e^{-2\tau R})\bigg)dA_{\bar\gamma_R}.
\end{split}
\end{equation*}
Since the divergence term integrates to zero and
\begin{equation*}
\int_{S_R}\tr_{\bar\gamma_R}e^T\,dA_{\bar\gamma_R}=2a_R+O(e^{(n-1-2\tau)R}),
\end{equation*}
we have
\begin{equation*}
\begin{split}
    &2\int_{S_R}\widehat H_R\,dA_{\bar\gamma_R}-2\int_{S_R}H_R\,dA_{\gamma_R}-\int_{S_R}\left(\div_{\mb}e-d\tr_{\mb}e\right)(\nu)\,dA_{\bar\gamma_R}\\
    &\qquad=-2(n-2)\coth(R)a_R+O(e^{(n-1-2\tau)R}).
\end{split}
\end{equation*}
We now show that the leading order term in the above expression is cancelled by the leading order term in the difference $J(X_R)-J(X_{R,0})$ in \eqref{eq-mass-split}. With $Q_{R,t}=A_{R,t}-\coth(R)\gamma_{R,t}$, which is controlled by Lemma \ref{lem-pinching}, the integrand in \eqref{eq-dualSchlafli} along $X_{R,t}$ is
\begin{equation*}
\begin{split}
    \langle H_{R,t}\gamma_{R,t}-A_{R,t},\partial_t\gamma_{R,t}\rangle&=(n-2)\coth(R)\tr_{\gamma_{R,t}}\partial_t\gamma_{R,t}\\
    &\quad+\left\langle(\tr_{\gamma_{R,t}}Q_{R,t})\gamma_{R,t}-Q_{R,t},\partial_t\gamma_{R,t}\right\rangle.
\end{split}
\end{equation*}
Since 
\begin{equation*}
\tr_{\gamma_{R,t}}\left(\partial_t\gamma_{R,t}\right)\,dA_{\gamma_{R,t}}=2\partial_t(dA_{\gamma_{R,t}}),
\end{equation*}
the first term integrates exactly to $2(n-2)\coth(R)a_R$. As $\partial_t\gamma_{R,t}=\gamma_R-\bar\gamma_R$, we have $|\partial_t\gamma_{R,t}|_{\gamma_{R,t}}\leq Ce^{-\tau R}$ by \eqref{eq-compactdecay}, so Lemma \ref{lem-dualSchlafli} and Lemma \ref{lem-pinching} give
\begin{equation*}
    J(X_R)-J(X_{R,0})=2(n-2)\coth(R)a_R+\begin{cases}O(e^{(1-\frac32\tau)R}), & n=3,\\ O(e^{(n-3-2\tau)R}), & n\geq4.\end{cases}
\end{equation*}
Combining these and inserting them into \eqref{eq-mass-split}, we see that the terms involving $a_R$ cancel and the remaining terms tend to zero since $\tau>\frac{n-1}{2}$.
\end{proof}

Combining Theorem \ref{thm-largesphere} with Conjecture \ref{conj1} applied to the regions $\Omega_R$ gives the converse of Theorem \ref{thm-alldim}.
\begin{cor}\label{cor-converse}
    Suppose that Conjecture \ref{conj1} holds in dimension $n$. Then $\m_{VR}(M,g)\geq0$ for every $(M,g)$ as in Theorem \ref{thm-largesphere} with $\scal_g\geq-n(n-1)$.
\end{cor}
\begin{proof}
For $R$ sufficiently large, $\Omega_R$ is compact with connected boundary $S_R$, and $H_R=(n-1)\coth(R)+O(e^{-\tau R})>0$. By \eqref{eq-compactdecay}, $\gamma_R$ has positive sectional curvature, and by Lemma \ref{lem-pinching}, $X_R$ is a strictly convex isometric embedding of $(S_R,\gamma_R)$ into $\mathbb H^n$. Conjecture \ref{conj1} applied to $(\Omega_R,g)$ therefore gives $\m_V(\Omega_R,g;X_R)\geq0$, and Theorem \ref{thm-largesphere} gives $\m_{VR}(M,g)\geq0$ in the limit $R\to\infty$.
\end{proof}

\bibliographystyle{abbrv}
\bibliography{Refs}

\end{document}